\documentclass[12pt]{article}
\usepackage{amsmath,amsfonts}
\usepackage{verbatim}
\usepackage{latexsym}
\usepackage{graphicx}
\usepackage{mathrsfs} 
\usepackage{amsmath}
\usepackage{stmaryrd}
\usepackage{xcolor}
\usepackage{bm}
\usepackage{cite}
\usepackage{amsthm,amsfonts,amssymb,amsmath,oldgerm}
\usepackage{epsfig}
\usepackage[normalem]{ulem}
\numberwithin{equation}{section}
\usepackage[thinlines]{easybmat}
\usepackage{graphicx}
\usepackage{caption}
\usepackage{float}
\usepackage{multirow}
\usepackage{tikz}

\makeatletter
\@addtoreset{equation}{section}
\renewcommand{\thesection}{\arabic{section}}
\renewcommand{\theequation}{\thesection.\arabic{equation}}
\begin{document}

\newcommand{\E}{\mathbb{E}}
\newcommand{\PP}{\mathbb{P}}
\newcommand{\RR}{\mathbb{R}}
\newcommand\numberthis{\addtocounter{equation}{1}\tag{\theequation}}
\newcommand{\CC}{\mathbb{C}}

\newcommand{\m}{\textcolor{magenta}}
\newcommand{\bl}{\textcolor{blue}}

\newtheorem{theorem}{Theorem}[section]
\newtheorem{remark}[theorem]{Remark}
\newtheorem{lemma}[theorem]{Lemma}
\newtheorem{coro}[theorem]{Corollary}
\newtheorem{defn}[theorem]{Definition}
\newtheorem{assp}[theorem]{Assumption}
\newtheorem{expl}[theorem]{Example}
\newtheorem{prop}[theorem]{Proposition}
\newtheorem{rmk}[theorem]{Remark}
\newtheorem{assumption}[theorem]{Assumption}

\newcommand\tq{{\scriptstyle{3\over 4 }\scriptstyle}}
\newcommand\qua{{\scriptstyle{1\over 4 }\scriptstyle}}
\newcommand\hf{{\textstyle{1\over 2 }\displaystyle}}
\newcommand\hhf{{\scriptstyle{1\over 2 }\scriptstyle}}
\newcommand{\LA}[1]{\ref{lemma:#1}}
\newcommand{\be}{\begin{equation}}
\newcommand{\ee}{\end{equation}}

\newcommand{\eproof}{\hfill $\Box$} 
\def\tl{\tilde}
\def\trace{\hbox{\rm trace}}
\def\diag{\hbox{\rm diag}}
\def\for{\quad\hbox{for }}
\def\refer{\hangindent=0.3in\hangafter=1}
\newcommand{\vvec}[1]{{\mathbf{#1}}}
\newcommand\wD{\widehat{\D}}
\def\FGhat{{\widehat{F}_{\Gamma}}}
\def\FGtilde{{\widetilde{F}_{\Gamma}}}
\def\FG{{F_{\Gamma}}}
\def\FGhatc{{\widehat{F}_{c,\widehat{\Gamma}}}}
\def\FGtildec{{\widetilde{F}_{c,\widehat{\Gamma}}}}
\def\FGc{{F_{c,\widehat{\Gamma}}}}
\renewcommand{\div}{\mathop{\sf div  }}
\def\MQ{{\mathcal Q}}
\def\MU{{\mathcal U}}
\def\A{{\cal A}}
\def\B{{\bf B}}
\def\D{{\cal D}}
\def\E{{\cal E}}
\def\Real{{\bf R}}
\def\T{{\cal T}}
\def\bT{{\bf T}}
\def\G{{\cal G}}
\def\F{{\cal F}}
\def\H{{\cal H}}
\def\L{{\bf L}}
\def\U{{\cal U}}
\def\bU{{\bf U}}
\def\bF{{\bf F}}
\def\uhat{{\widehat{u}}}
\def\qhat{{\widehat{\bf q}}}
\def\Hhat{{\hat{\cal H}}}
\def\Htilde{{\tilde{\cal H}}}
\def\I{{\cal I}}
\def\Ktilde{{\widetilde{K}}}
\def\Wtilde{{\widetilde{W}}}
\def\Khat{{\widehat{K}}}
\def\Kbar{{\overline{K}}}
\def\barlambda{{\overline{\lambda}}}
\def\Kbreve{{\breve{K}}}
\def\M{{\cal M}}
\def\Mhat{{\widehat{M}}}
\def\N{{\cal N}}
\def\Khat{{\widehat{K}}}
\def\PDr{{P_{\Delta}}}
\def\PBD{{P_{_D}}}
\def\Q{{\cal Q}}
\def\bfQ{{\bf {\cal Q}}}
\def\RBM{{\rm RBM}}
\def\V{{\cal V}}
\def\W{{W}}
\def\What{{\widehat{W}}}
\def\PDr{{P_{\Delta}}}
\def\Stilde{{\widetilde{{\bf S}}}}
\def\Stildeeps{{\widetilde{S}}_{\large\varepsilon}}
\def\Seps{S_{\large\varepsilon}}
\def\Sepsdelta{S_{{\varepsilon},\Delta}}
\def\Sdelta{S_{\Delta}}
\def\Stildeepsdelta{{\widetilde{S}}_{{\large\varepsilon},\Delta}}
\def\Wtilde{{\widetilde{W}}}
\def\WtildeG{{\widetilde{\bf W}}_\Gamma}
\def\bRtilde{{\widetilde{\bf R}}}
\def\Rtilde{{\widetilde{ R}}}
\def\Rbar{{\widebar{R}}}
\def\ker{{\rm \bf ker \, }}
\def\range{{\rm \bf range \, }}
\def\diver{{\rm div \, }}
\def\rot{{\rm rot \, }}
\def\>{\raisebox{-1ex}{$\; \stackrel{\textstyle >}{\sim } \; $}}
\def\<{\raisebox{-1ex}{$ \; \stackrel{\textstyle <} {\sim } \; $}}
\def\endproof{\begin{flushright} $\Box $ \end{flushright}}
\def\uG{{\mu_\Gamma}}
\def\uE{{\mu_{{\mathcal A},\Gamma}}}
 \def\pE{{p_{{\mathcal A},\Gamma}}}
\def\vE{{v_{{\mathcal A},\Gamma}}}
\def\wE{{w_{{\mathcal A},\Gamma}}}
\def\uH{{u_{{\mathcal H},\Gamma}}}
\def\wG{{w_\Gamma}}
\def\Imap{{I_H^{\Omega^i}}}
\def\Imapj{{I_H^{\Omega^j}}}
\def\Ibmap{{I_H^{\partial\Omega^i}}}
\def\Ibmapj{{I_H^{\partial\Omega^j}}}
\def\Ibmapk{{I_H^{\partial\Omega^k}}}
\def\Ibmapl{{I_H^{\partial\Omega^l}}}
\def\Ktilde{{\widetilde{K}}}
\def\Btilde{{\widetilde{B}}}
\def\phitilde{{\widetilde{\varphi}}}
\def\Ntilde{{\widetilde{N}}}
\def\Ztilde{{\widetilde{Z}}}
\def\Atilde{{\widetilde{A}}}
\def\Khat{{\widehat{K}}}
\def\Kbar{{\overline{K}}}
\def\Kbreve{{\breve{K}}}
\def\M{{\cal M}}
\def\Mhat{{\widehat{M}}}
\def\N{{\mathcal N}}
\def\Khat{{\widehat{K}}}
\def\PDr{{P_{\Delta}}}
\def\PBD{{P_{_D}}}
\def\Q{{\cal Q}}
\def\RBM{{\rm RBM}}
\def\V{{\cal V}}
\def\W{{\bf W}}
\def\P{{\bf A}}
\def\f{{\bf f}}
\def\What{{\widehat{W}}}
\def\wbar{{\overline{w}}}
\def\PDr{{P_{\Delta}}}
\def\STG{{\Stilde_\Gamma}}
\def\KTG{{\widetilde{K}_\Gamma}}
\def\BTG{{\widetilde{B}_\Gamma}}
\def\NTG{{\widetilde{N}_\Gamma}}
\def\ZTG{{\widetilde{Z}_\Gamma}}
\def\Utilde{{\widetilde{U}}}
\def\Stildeeps{{\widetilde{S}}_{\large\varepsilon}}
\def\Seps{S_{\large\varepsilon}}
\def\Sepsdelta{S_{{\varepsilon},\Delta}}
\def\Sdelta{S_{\Delta}}
\def\Stildeepsdelta{{\widetilde{S}}_{{\large\varepsilon},\Delta}}
\def\Wtilde{{\widetilde{W}}}
\def\Wbar{{\overline{W}}}
\def\ker{{\rm \bf ker \, }}
\def\range{{\rm \bf range \, }}
\def\diver{{\rm div \, }}
\def\rot{{\rm rot \, }}
\def\>{\raisebox{-1ex}{$\; \stackrel{\textstyle >}{\sim } \; $}}
\def\<{\raisebox{-1ex}{$ \; \stackrel{\textstyle <} {\sim } \; $}}
\def\u{{{\bf u}}}
\def\v{{{\bf v}}}
\def\q{{{\bf q}}}
\def\SGS{{\widehat{{\bf O}}_\Gamma}}
\def\SGSS{{{\bf Z}_\Gamma}}
\def\mue{{|\mu|}}
\def\gtilde{{\widetilde{g}}}
\def\ctilde{{\tilde{c}}}
\def\ytilde{{\widetilde{y}}}
\def\Ttilde{{\widetilde{T}}}
\def\Mtilde{{\widetilde{M}}}
\def\Vtilde{{\widetilde{V}}}
\def\hatI{{\widehat{I}}}
\def\hatGamma{{\widehat{\Gamma}}}
\def\barR{{\overline{R}}}
\def\hatbarR{\widehat{{\overline{R}}}}
\def\RtildeG{{\widetilde{R}_\Gamma}}
\def\bRtildeG{{\widetilde{\bf R}_\Gamma}}
\def\hatRtilde{{\widehat{\widetilde{R}}}}
\def\hatDelta{{\widehat{\Delta}}}
\def\hatD{{\widehat{D}}}
\def\hatE{{\widehat{E}}}
\def\hatB{{\widehat{B}}}
\def\hatP{{\widehat{P}}}
\def\hatR{{\widehat{R}}}
\def\hatM{{\widehat{M}}}
\def\hatN{{\widehat{N}}}
\def\hatA{{\widehat{A}}}
\def\hatPi{{\widehat{\Pi}}}
\def\hatH{{\hat{H}}}
\def\hatu{{\hat{u}}}
\def\hata{{\hat{a}}}
\def\hatdelta{{\widehat{\delta}}}
\def\hatS{{\widehat{S}}}
\def\K{\left(\hatRtilde_{\hatGamma}^{T}\Ttilde\hatRtilde_{\hatGamma}\right)}
\def\logHh{\left(1+\log\frac{H}{h}\right)}
\def\q{{{\bf q}}}
\def\vvecV{{{\bf V}}}
\def\vvecn{{{\bf n}}}
\def\P{{{\bf A}}}
\def\r{{{\bf r}}}
\def\x{{{\bf x}}}
\def\p{{{\bf p}}}
\def\xG{{{x_\Gamma}}}
\def\yG{{{y_\Gamma}}}
\def\uG{{{u_\Gamma}}}
\def\vG{{{v_\Gamma}}}
\def\vbeta{{{\bm \beta}}}
\def\Lhat{\widehat{\Lambda}}
\def\Ltilde{\widetilde{\Lambda}}
\newcommand{\EQ}[1]{(\ref{equation:#1})}
\def\beginproof{\indent {\it Proof:~}}
\def\endproof{\qquad $\Box $}
\def\mymax{{C_L(\epsilon,H,h)}}
\def\SG{{S_\Gamma}}
\def\Lambdae{{\bf\Lambda}}
\def\b{{\bf b}}
\def\g{{\bf g}}
\def\f{{\bf f}}
\def\E{{\bf E}}
\def\P{{\bf A}}
\def\S{{\bf S}}
\def\w{{\bf w}}
\def\R{{\bf R}}
\def\D{{\bf D}}
\def\lambdae{{\bf \lambda}}
\def\Z{{\bf Z}}
\def\z{{\bf z}}
\def\l{{\langle}}
\def\r{{\rangle}}
\def\Tb{{\bf T}}
\def\M{{\bf M}}
\def\O{{\widehat{\bf O}}}
\def\wS{{\widetilde{S}}}
\def\y{{\bf y}}
\def\tZ{\widetilde{\bf Z}}
\def\tB{\widetilde{\bf B}}

\def\Cone{\nu_{1,\epsilon,\tau_K,h}}

\def\Ctwo{\nu_{\epsilon,\tau_K,h}}

\def\Cthree{\nu{3,\epsilon,\tau_K,h}}

\def\C4{{C_{4,\epsilon,{\bm\beta},\tau_K,h}}}

\newcommand{\xuemin}{\textcolor{red}}
\newcommand{\jin}{\textcolor{violet}}

\title{BDDC for reaction-diffusion equations with complex coefficients}

\date{}

\author {Xuemin Tu\thanks{Department of Mathematics, University of Kansas, 1460 Jayhawk Blvd, Lawrence, KS 66045-7594, U.S.A, E-mail:
    {xuemin@ku.edu}}
\and Sheena Zeng   \thanks{Department of Mathematics, University of Kansas, 1460 Jayhawk Blvd, Lawrence, KS 66045-7594, U.S.A, E-mail:
    {zengs@ku.edu}}
\and  Jinjin Zhang\thanks{{Department of Mathematics and Statistics, University of Maryland Baltimore County, Baltimore, MD 21250, U.S.A, E-mail:
{jinjinz@umbc.edu}}}}

\maketitle

\begin{abstract}
    In this paper, balancing domain decomposition by constraints (BDDC) algorithms are developed for  linear systems arising 
    from finite element discretizations  of reaction-diffusion equations with complex coefficients. An important application of these equations lies in parallel-in-time algorithms, where a large number of {such linear systems} must be solved. Following finite element discretizations, each complex-valued system is reformulated as an equivalent real block system and solved using a BDDC-preconditioned GMRES method. Under a set of easily verifiable assumptions, our analysis shows that, provided the subdomain size is sufficiently small, the number of BDDC-preconditioned GMRES iterations required for convergence is independent of both the number of subdomains and the complex coefficient, and depends only weakly on the subdomain problem size. Numerical experiments confirm the theoretical findings. Although the theoretical convergence bound is not sharp, our numerical results further demonstrate that the iteration counts remain uniformly bounded for problems with highly discontinuous coefficients across the subdomain interfaces.
    %, provided that the subdomain size is sufficiently small.
\end{abstract}

\section{Introduction}
Reaction-diffusion equations have many applications. In the physical world, they are used to model a variety of biological phenomena, from the spread of epidemics to pattern formation \cite{Murray2003}. The inclusion of complex coefficients in such equations allows for a wider range of applications. 
%One prominent example is a complex-shifted Laplacian system, which has been used, for instance, as a preconditioner for the Helmholtz equation \cite{EOV2006, LLH2025}. 
Such systems also play  major role in the implementation of parallel-in-time algorithms when solving parabolic problems. For instance, in ParaDiag algorithms \cite{gander_paradiag}, one step requires solving a large number of %complex-shifted %Laplacian 
{linear systems}, all with different complex coefficients. These linear solvers account for most of the computational cost of ParaDiag. Motivated by this application, in this paper, we develop a framework for a robust, scalable preconditioned solver for finding numerical solutions to reaction-diffusion equations with complex coefficients.

To solve linear systems with complex-valued coefficient matrices, one can either work directly in complex arithmetic or reformulate the systems as equivalent real block matrix systems \cite{DH2001}. The Quasi-Minimal Residual (QMR) method can be applied directly to complex-valued systems, with or without preconditioning \cite{FreundNachtigal1991}. A transpose-free variant of QMR was subsequently proposed in \cite{Freund1993}. The QMR method and its ILU-preconditioned variant were tested on several problems in \cite{ANA2014}, where the authors concluded that these methods lack robustness. In this paper, we adopt the latter approach.

\begin{comment}
For linear systems arising from finite element discretizations of diffusion–reaction problems, one approach is to reformulate the complex-valued system as an equivalent real-valued symmetric indefinite system and then apply a block-diagonally preconditioned MINRES method, as in \cite{LLH2025}.
Motivated by the potential extension to more general nonsymmetric diffusion–convection–reaction problems, we instead reformulate the complex-valued system as an equivalent real-valued nonsymmetric positive definite system and employ the generalized minimal residual (GMRES) method as in \cite{ANA2014,DH2001}. 
\end{comment}

For equivalent real formulations, block-diagonal, block-triangular, shifted skew-symmetric,
and Hermitian/skew-Hermitian splitting (HSS) preconditioners are studied with the generalized minimal residual (GMRES) and biconjugate gradient stabilized method (BiCGSTAB)
in~\cite{BenziBertaccini2008}, along with flexible GMRES
for inexact block-triangular preconditioning.
Parameterized block-diagonal and block-triangular
preconditioners for equivalent real formulations of complex
symmetric linear systems are analyzed and optimized
in~\cite{LiaoZhang2019}, and their performance is evaluated
using the minimum residual method (MINRES) and GMRES, respectively.
{For linear systems arising from discretizations of reaction-diffusion problems, a real symmetric indefinite formulation can be solved using MINRES with an absolute-value-based symmetric positive definite block-diagonal preconditioner; see, e.g.,~\cite{LLH2025}. Another class of effective preconditioners for $2\times 2$ block systems is based on the preconditioning for square blocks (PRESB) approach \cite{Axelsson2020PRESB,Axelsson2020Optimality}, which exploits certain symmetry properties of the block structure. Motivated by the goal of developing a framework that can also accommodate more general nonsymmetric diffusion–convection–reaction problems, we instead reformulate the complex-valued system as an equivalent real-valued nonsymmetric positive definite system and employ GMRES, following the approaches in \cite{ANA2014,DH2001}. }

To obtain efficient algorithms, the preconditioners are the key.
Domain decomposition methods (DDMs)  split a larger, global problem into smaller subdomain problems, which can usually be solved in parallel. The theoretical framework behind DDMs is well-established; see \cite{Toselli:2004:DDM}. 
Several domain decomposition methods have been developed for nonsymmetric systems, including overlapping methods \cite{3cai,1caiwid,2caiwid} and nonoverlapping methods \cite{Gastaldi:1996:ADD,Achdou:2000:DDAD}.
The balancing domain decomposition by constraints (BDDC) method
\cite{Dohrmann:2003:PSC} is a popular nonoverlapping domain decomposition approach that is well suited to this class of problems. BDDC methods have been successfully applied to a variety of nonsymmetric problems, including advection–diffusion, Oseen, and elliptic optimal control problems 
\cite{TuLi:2008:BDDCAD,TZAD2021,TZOseen2022,LZ2026}. The BDDC algorithms are particularly attractive due to their typically subdomain-independent convergence behavior.

In this paper, we introduce a BDDC-preconditioned GMRES solver for our diffusion-reaction problems. Under a set of easily verified assumptions, we follow ideas from \cite{TuLi:2008:BDDCAD,TZAD2021,LZ2026} to prove the lower and upper bounds needed for the GMRES convergence estimate \cite{eielsc}. In particular, we show that, under these assumptions, provided the subdomain size is sufficiently small, the convergence rate is independent of the number of subdomains and the complex coefficient, and is weakly dependent on the subdomain problem size. Numerical experiments confirm our theoretical results. {Unlike \cite{TuLi:2008:BDDCAD,TZAD2021,LZ2026}, our setting also allows for jumps in the diffusion coefficient across subdomain interfaces. The theoretical analysis imposes a restriction on the subdomain size, primarily arising from the lower-bound estimate. Nevertheless, we include numerical experiments with discontinuous diffusion coefficients across subdomain interfaces. Although these cases fall outside the scope of our theoretical analysis, the observed iteration counts remain uniformly bounded in the tested cases.}
%when the subdomain size is sufficiently small.

The paper is organized as follows. In Section 2, the model problem is given and the linear system from  the finite element discretizations is reformulated into a real block-matrix system. Section 3 describes the domain decomposition process, where the system is reduced to an interface problem, and the subsequent formulation of the BDDC preconditioner. In Section 4, the convergence analysis of the BDDC-preconditioned GMRES algorithm is conducted. Section 5 provides proofs of two technical lemmas used in the previous section. Finally, Section 6 provides  numerical experiments conducted in support of the main result.

\section{Problem setting}
We consider the following  diffusion reaction equation on a two-dimensional polygonal domain $\Omega$:
\begin{equation}\label{eq:modelproblem}
  \begin{cases}
    - \nabla \cdot ( \rho \nabla u) + \lambda u = f, & \text{in } \Omega, \\
    u(x,y) = 0, & \text{on } \partial \Omega,
  \end{cases}
\end{equation}
where $\lambda \in \mathbb{C}$  and  $\rho$ is a positive function in $L^{\infty}(\Omega)$ satisfying 
\begin{equation}
\operatorname{Re} (\lambda)>0,\quad {\gamma_l \leq \rho (\vvec{x})\leq\gamma_u} \quad \mbox{for a.e.}\quad \vvec{x} \in \Omega.
\end{equation}
%$\lambda \in \mathbb{C}$. 

We discretize \eqref{eq:modelproblem} using a linear finite element
method and denote $\T_h$ to be a shape-regular and quasi-uniform triangulation
of $\Omega$. The characteristic element size is $h$ and the
elements are denoted by $K_e$.  $P_1(D)$ is  the space of linear polynomials on $D$. We define the finite element space to be 
\begin{align*}
  {W}=\{u\in H^1_0(\Omega): u|_{K_e} \in P_1(K_e)~
  \forall K_e\in \T_h\}.
\end{align*}
Let $\dim(W) = N_x$. Then, a finite element discretization results in the
following linear system
\begin{equation}\label{eq:model_fem}
  \left(\lambda M + K\right) U = b,
\end{equation}
where $M$ and $K$ are the $N_x \times N_x$ mass and stiffness matrices, respectively, $U$ is the solution vector, and $b$ is the right-hand side vector.

Since $\lambda \in \CC$, we can rewrite \eqref{eq:model_fem} in terms
of its real and imaginary parts  by denoting 
$$\lambda = r + i \mu, \quad b = F + i G, \quad \text{and} \quad U = u + i v,$$ 
where $r$, $\mu$, $F$, $G$, $u$, and $v$ are real.
%\begin{gather*}
%  \lambda_{1,n} =1-\alpha^{1/N_t}e^{-2 \pi i (n-1) /N_t} \\
%  = \left[1 - \alpha^{1/N_t} \cos \left(\frac{2 \pi (n-1)}{N_t}\right)\right] - i \left[\alpha^{1/N_t} \sin\left(\frac{2 \pi (n-1)}{N_t}\right)\right] = r_n + i \mu_n.
%\end{gather*}
Then \eqref{eq:model_fem} becomes
 \begin{equation}\label{step2eq}
  \P \x= \left[\begin{array}{cc}  K+r M  & - \mu M \\
  \mu M & K + r M \end{array} \right]
  \left[\begin{array}{c} u\\v\end{array}\right]=\left[\begin{array}{c}F\\G\end{array}\right]=\b,
  \end{equation}
The matrices $K$ and $M$ are symmetric positive definite; therefore,
$\P$ is positive definite but nonsymmetric unless $\mu=0$. Hence,
we will use the generalized minimal residual method (GMRES) to solve
\eqref{step2eq}. In the next section, we will introduce a domain
decomposition preconditioner for the GMRES method.

\begin{comment}
In our analysis, we assume that $\lambda = r + i \mu$ satisfies the following conditions. 
\begin{assumption}
There is a $0<\epsilon<1$ such that $r=$ $\sqrt{r}+\frac{{|\mu|}}{\sqrt{r}}$ and $\frac{{|\mu_n|}}{\sqrt{r_n}}$
are bounded.
\end{assumption}
\begin{assumption}\label{assumption2}
$\frac{|\mu_n|}{r_n}$ is bounded.    
\end{assumption}
We note that although Assumption \ref{assumption2} is not necessary in our analysis, it does simplify matters greatly. We will provide analysis for when $\frac{|\mu_n|}{r_n}$ is unbounded as well.
\end{comment}

\begin{remark}\label{remark:structure}
     We note that  \eqref{step2eq} has a different structure from the
nonsymmetric system 
arising from the Oseen equation studied in \cite{TZOseen2022}. Both systems have the  form
\begin{equation*}
\left[\begin{array}{cc}  A  &
B\\             C&
                                                             D\end{array}
                                                                 \right].
\end{equation*}
For the nonsymmetric system in \cite{TZOseen2022}, $A\neq A^T$, but $B^T=C$ and
$D=0$.  In our system, $A=D=A^T$, but $B^T=-C$.  This difference will
introduce extra challenges in our analysis in Section
\ref{sec:analysis}, so a new approach must be taken.  

   \end{remark}

\section{BDDC formulation}

In this section, we form the preconditioned BDDC algorithm, starting with decomposing the spatial domain $\Omega$ in \eqref{eq:modelproblem} into $N$ nonoverlapping subdomains $\Omega_i$. Each subdomain has diameter $H_i$ for $i=1, \dots, N$, with $H = \max_iH_i$. Furthermore, each subdomain is the union of shape-regular coarse triangles, the number of which is uniformly bounded. The coefficient $\rho(\x)$ in \eqref{eq:modelproblem} is assumed to be constant in each subdomain. %\m{Suggestion for previous sentence: In our analysis, we take the coefficient $\rho(\x)$ in \eqref{eq:modelproblem} to be constant in each subdomain; in our numerical experiments, we also consider a discontinuous $\rho$.}

From here, we define the interface between subdomains, $\Gamma = \left(\cup_i \partial \Omega_i\right) \setminus \partial \Omega$, and the set of interface nodes, $\Gamma_h =\left(\cup_{i\ne j}\left(\partial \Omega_{i,h}\cap\partial \Omega_{j,h}\right)\right) \setminus \partial \Omega_h$. Here, $\partial \Omega_{i,h} $ is the set of nodes on $\partial \Omega_i$, and $\partial \Omega_{h} $ is the set of nodes on $\partial \Omega$.

%\textcolor{magenta}
The purpose of the domain decomposition is to reduce the global problem \eqref{step2eq} to a subdomain interface problem. From the finite element space $W$, we define the subspaces $W_I$ and $W_\Gamma$, which represent the degrees of freedom associated with the interior and interface variables, respectively. We can rewrite these subspaces in terms of their subdomain spaces as $W_I = \bigoplus_{i=1}^N W_I^{(i)}$ and $W_{\Gamma} = \prod_{i=1}^N W_{\Gamma}^{(i)}$.

We further define the subspace $\widehat{W}_\Gamma$ to be the set of functions in $W_{\Gamma}$ that are continuous across the subdomain interface. We can then rewrite the finite element space $W$ as 
$W=W_I\bigoplus\widehat{W}_{\Gamma}=\bigoplus_{i=1}^{N}W_I^{(i)}\bigoplus\widehat{W}_{\Gamma}$.
To go between a given subdomain interface space $W_\Gamma^{(i)}$ and $\widehat{W}_\Gamma$, we define the restriction operator $R_\Gamma^{(i)}$, which maps functions in $\widehat{W}_\Gamma $ to their subdomain components in $W_\Gamma^{(i)}$. We set $R_\Gamma = \bigoplus_{i=1}^N R^{(i)}_\Gamma$.

We are now able to assemble the global problem \eqref{step2eq} from the subdomain problems
\begin{equation}
\label{equation:dissubupl} 
\P^{(i)}\x^{(i)}=\b^{(i)},
\end{equation} 
where
$$\P^{(i)}=\left[
\begin{array}{cc} 
\P^{(i)}_{II} & \P^{(i)}_{I\Gamma}\\
\P^{{(i)}}_{\Gamma I} &\P^{(i)}_{\Gamma\Gamma}
\end{array} \right],\quad \x^{(i)}=\left[
\begin{array}{c} 
\x^{(i)}_I\\
\x^{(i)}_{\Gamma}
 \end{array}
\right]\in 
\W^{(i)}_I\times 
\W^{(i)}_{\Gamma}, \quad \mbox{and} \quad \b^{(i)} = 
\left[ \begin{array}{l} 
 \b^{(i)}_I \\
 \b^{(i)}_\Gamma
\end{array} \right].$$ 

We note that here and throughout the rest of the paper, certain bold letters represent the tensor products of spaces. For example, we define $\W=W\times W$, $\W_I=W_I\times W_I$, and $\W_\Gamma=W_\Gamma\times W_\Gamma$. Meanwhile, the bold $\R$ will be used to represent block diagonal matrices, such as $\R_\Gamma=\diag(R_\Gamma,R_\Gamma)$. 

We reduce each subdomain problem to become an interface problem by eliminating the interior variables $\x_I^{(i)}$ independently. When we do this, we obtain the subdomain Schur complement
\begin{equation}\label{localSchur}
  \S^{(i)}_\Gamma=
 \P_{\Gamma\Gamma}^{(i)}-\P_{\Gamma
    I}^{(i)}\left(\P_{II}^{(i)}\right)^{-1}\P^{(i)}_{I\Gamma},
  \end{equation}
and we define $\S_\Gamma$ to be the direct sum of the $\S_{\Gamma}^{(i)}$.

Now, with the restriction operator and subdomain problems, we assemble the global interface problem: find $\x_{\Gamma}\in \widehat{\W}_\Gamma$ such that
\begin{equation}
\label{equation:continuousinterface} 
\widehat{\S}_{\Gamma}\x_{\Gamma} =\b_{\Gamma},
\end{equation}
where $\b_\Gamma = \sum_{i=1}^N \R_\Gamma^{(i)^T}
\b_\Gamma^{(i)}$, and
 \be
\label{equation:SGammahat} \widehat{\S}_\Gamma = \R_{\Gamma}^T
\S_\Gamma \R_{\Gamma} = \sum_{i=1}^N \R_{\Gamma}^{(i)^T}
\S_\Gamma^{(i)} \R_{\Gamma}^{(i)}. \ee 
The matrix $\widehat{\S}_{\Gamma}$, defined on $\widehat{\W}_\Gamma$, is positive definite yet asymmetric. Therefore, we will use a preconditioned GMRES method to solve \eqref{equation:continuousinterface}; specifically, we will be using the aforementioned BDDC preconditioner.

\subsection{The preconditioner}
To form the BDDC preconditioner matrix, we define a few more spaces and operators. We first further decompose the interface space into its primal and dual variables, denoted by $\widehat{W}_{\Pi}$ and $W_{\Delta}$, respectively. The partially assembled interface space is
$$
\Wtilde_{\Gamma} = \widehat{W}_{\Pi} \bigoplus
W_{\Delta} = \widehat{W}_{\Pi} \bigoplus \left(
\prod_{i=1}^N W^{(i)}_\Delta \right).
$$
This space is characterized by maintaining continuity only across the primal variables while relaxing continuity conditions elsewhere, allowing the local subdomain problems to be nonsingular.
The space of primal variables $\widehat{W}_{\Pi}$ is spanned by the subdomain interface vertex/edge basis functions that have constant values at the edge nodes. Following \cite{Li:2004:FBC} and
\cite{Klawonn:2004:FDP}, we can explicitly represent these degrees of freedom using a change of variables. Meanwhile, the $W^{(i)}_{\Delta}$ are spanned by the remaining interface degrees of freedom that are zero on the vertices or have an average value of zero over each edge. 

We now introduce a few more restriction operators between different spaces, starting with those that map functions in to their subdomain components in various spaces. $\overline{R}_{\Gamma}^{(i)}$ maps functions in ${\Wtilde}_\Gamma$ to their subdomain components in $W_{\Gamma}^{(i)}$, corresponding to $\Omega_i$. $R_\Pi^{(i)}$ maps vectors in $\widehat{W}_\Pi$ to their subdomain components in $W^{(i)}_{\Pi}$. $R^{(i)}_\Delta$ maps functions from $\widehat{W}_\Gamma$ to their subdomain components in $W_\Delta^{(i)}$. $\Rtilde^{(i)}_\Delta$ maps functions from ${\Wtilde}_\Gamma$ to their subdomain components in $W_\Delta^{(i)}$.

We define the remaining restriction operators. $R_{\Gamma \Pi}$ maps functions from $\widehat{W}_\Gamma$ to $\widehat{W}_\Pi$. $\Rtilde_{\Gamma \Pi}$ is a 
restriction operator from $W_\Gamma$ to $\widehat{W}_\Pi$. $\overline{R}_{\Gamma}:{\Wtilde}_\Gamma\rightarrow W_\Gamma$ is
 the direct sum of the $\overline{R}_{\Gamma}^{(i)}$, and
$\Rtilde_\Gamma: \widehat{W}_\Gamma \rightarrow
{\Wtilde}_\Gamma$ is the direct sum of $R_{\Gamma \Pi}$ and  
$R_\Delta^{(i)}$.

Lastly, we define the positive scaling factor  $\delta_i^{\dagger}(x)$. For $\gamma\in [1/2, \infty)$, let
$$\delta^{\dagger}_i(x)=\frac{\rho_i^{\gamma}(x)}{\sum_{j\in {\cal N}_{x}}\rho^{\gamma}_j(x)},
 ~~~~x\in \partial \Omega_{i,h} \cap \Gamma_h,$$
where ${\cal N}_x$ is the set of indices $j$ of the subdomains such that $x\in \partial \Omega_j$. Since we assumed $\rho_i(x)$ to be constant in each subdomain, $\delta^{\dagger}_i(x)$ is constant on each edge. Using the scaling factor, we obtain the scaled restriction operators $R^{(i)}_{D,\Delta}$ by multiplying each row of  $R^{(i)}_{\Delta}$ with $\delta_i^{\dagger}(x)$. From here, the scaled operator $\Rtilde_{D,\Gamma}$ is the direct sum of $R_{\Gamma\Pi}$ and the $R^{(i)}_{D,\Delta}$. 

Using the notational conventions mentioned previously, the tensor products of spaces are denoted by bold letters; that is, $\widehat{{\bf W}}_\Gamma=\widehat{W}\times \widehat{W}$, $\WtildeG=\widetilde{W}_\Gamma\times \widetilde{W}_\Gamma$. Meanwhile,
$\widetilde\R_{\Gamma}=diag(\widetilde{R}_\Gamma,\widetilde{R}_\Gamma)$
$\overline\R_{\Gamma}=diag(\overline{R}_\Gamma,\overline{R}_\Gamma)$
and $\widetilde\R_{\D,\Gamma}=diag(\Rtilde_{D,\Gamma},\Rtilde_{D,\Gamma})$.

We can finally define the preconditioned BDDC algorithm to solve \eqref{equation:continuousinterface}. We define the Schur complement $\Stilde_\Gamma$ on the partially assembled interface space $\WtildeG$ by
\be
\label{equation:SGammatilde1} \Stilde_\Gamma =
\overline{{\bf R}}_{\Gamma}^T \S_\Gamma \overline{{\bf R}}_{\Gamma}.
 \ee 

The preconditioned BDDC algorithm is: find $\x_\Gamma\in \widehat{{\bf W}}_\Gamma$ such that
\begin{equation}
\label{equation:BDDC} {\bRtilde_{\D,\Gamma}^T} \Stilde_{\Gamma}^{-1} 
{\bRtilde_{\D,\Gamma}} 
\widehat{{\bf S}}_{\Gamma}\x_{\Gamma} = {\bRtilde_{\D,\Gamma}^T}  \Stilde_{\Gamma}^{-1} 
{\bRtilde_{\D,\Gamma}} \b_{\Gamma}.
\end{equation}
We solve this nonsymmetric problem using the GMRES method.

%The BDDC preconditioner for solving the global interface 
% problem \EQ{continuousinterface} is 
%\be
%\label{equation:precond2} M^{-1} =
%\Rtilde_{D,\Gamma}^T\Stilde_{\Gamma}^{-1}   \Rtilde_{D,\Gamma}.
% \ee 

\section{Convergence analysis of the BDDC preconditioned GMRES} \label{sec:analysis}

In this section, we prove the convergence of the BDDC
preconditioned GMRES methods. In particular, we focus on the dependence of the GMRES  convergence
rate on {the PDE \eqref{eq:modelproblem} parameters $\rho$ and $\lambda$,} the subdomain size $H$, and the mesh size $h$. We always use $c$ and $C$ to
represent  generic positive constants independent of \xuemin{$\rho$}, $\lambda$, $H$, and $h$.

{In the following subsections, we introduce some bilinear forms, the related norms, and subdomain extensions. Then, lower and upper bounds are given for the preconditioned GMRES algorithms.}

% Estimates section moved to other paper! 10/5/26

\subsection{{Bilinear forms, norms, and subdomain extensions}}
{In this subsection, we define the relevant 
  bilinear forms, norms, and subdomain extensions needed to analyze the BDDC algorithm used
  to solve the system in \eqref{step2eq}.}

For any $u, v\in W$, the finite element space, we denote
$(u,v)_D=\int_D uv$, where $D\subset \Omega$. The $L^2$ norm will be
denoted as $\|u\|^2_D=(u,u)_D$. We write $\|u\|^2_\Omega=(u,u)=\|u\|^2$ when
$D=\Omega$. 

We first define several useful matrices. Let % Define the symmetric and skew-symmetric parts of $\P$ as follows:
\begin{align}
    &B:=K+r M, \quad \B=\frac12(\P+\P^T)=\begin{bmatrix} B& {\bf 0}\\ {\bf 0} &B\end{bmatrix},\label{Bdefmatrix}\\
    &\Z=\frac12(\P-\P^T)=\begin{bmatrix}{\bf 0} & -\mu M\\ {\mu}M
      &{\bf 0}\end{bmatrix}, \quad\M=\begin{bmatrix}
      {|\mu|} M& {\bf 0} \\{\bf 0} &{|\mu|} M \end{bmatrix}, \quad {\bf O}=\B+\M.\label{Zdefmatrix}
\end{align}
We note that $\B$ and $\Z$ are the symmetric and skew-symmetric parts
of $\P$, which we defined in \eqref{step2eq}. Using these matrices, we define and provide properties of the corresponding norms and bilinear forms.

%\subsection{\textcolor{magenta}{Schur complement and related norms}}
\begin{comment}
Define the finite element space 

\begin{align*}
    {W}=\{x: x\in P_1(K) \textcolor{magenta}{\text{ for all }} K\in \T_h, \text{ and } x|_{\partial\Omega}=0\}.
\end{align*}
Let $\W=W\times W$.
For notational simplicity, we drop the subscript $n$. The matrix system \eqref{step2eq} can be written as:
\begin{align*}
\begin{bmatrix}
{\P_{II}}&{\P_{I\Gamma}}\\
{\P_{\Gamma I}}& {\P_{\Gamma\Gamma}}
\end{bmatrix}\begin{bmatrix}
x_{n,I}\\
y_{n,I}\\
x_{n,\Gamma}\\
y_{n,\Gamma}
\end{bmatrix}=\begin{bmatrix}
F_{n,I}\\
G_{n,I}\\
F_{n,\Gamma}\\
G_{n,\Gamma}\\
\end{bmatrix}.
\end{align*}
By eliminating $x_{n,I},y_{n,I}$, we can obtain the following Schur complement 
\begin{align*}
\S_\Gamma=\P_{\Gamma\Gamma}-\P_{\Gamma I}\P^{-1}_{II}\P_{I\Gamma},
\end{align*}
then we have
\begin{align*}
S_\Gamma\begin{bmatrix}
x_{n,\Gamma}\\
y_{n,\Gamma}\\
\end{bmatrix}={b}_{\Gamma}
\end{align*}
\end{comment}

{For notational convenience, we use \(p\) and \(q\) to denote both the functions and their corresponding column vectors of degrees of freedom, and adopt the conventions
\[
(p,q)^T := \begin{bmatrix} p \\ q \end{bmatrix},
\qquad
(p,q) := \begin{bmatrix} p^T, q^T \end{bmatrix}.
\]}
{These conventions also apply to interface and interior vectors.}

For any {$(p,q)^T, (u,v)^T\in \W=W\times W$}, we define the following bilinear form 
\begin{align*}
a((p,q)^T;(u,v)^T)&={(u,v)\P(p,q)^T }\\
%=\begin{pmatrix}
%u^T& v^T 
%\end{pmatrix}
%\P\begin{pmatrix}
%p\\
%q
%\end{pmatrix}\\
&=(\rho\nabla p,\nabla u)+{r}(p,u)-\mu(q,u)+ (\rho\nabla q,\nabla v)+r(q,v)+\mu(p,v)\numberthis\label{adef}.
\end{align*}

We then define the symmetric bilinear form
\begin{align*}
b((p,q)^T;(u,v)^T)&={(u,v)\B(p,q)^T }\\\
&=(\rho\nabla p,\nabla u)+r(p,u)+(\rho\nabla q,\nabla v)+r(q,v), \numberthis\label{Bdef}
\end{align*}
and  the skew-symmetric bilinear form
\begin{align}\label{Zdef}
z((p,q)^T;(u,v)^T)={(u,v)\Z(p,q)^T }=-\mu(q,u)+\mu(p,v).
\end{align}

We also define the following norms:
\begin{align}
\|(p,q)^T\|^2_{\B}:&{=(p,q)\B(p,q)^T}=(p,q)\P(p,q)^T\notag\\
&={\|\rho^{\frac12}\nabla p\|^2+\|\rho^{\frac12}\nabla q\|^2+r\|p\|^2+r\|q\|^2},\label{normP}\\
\|(p,q)^T\|^2_{\M}:&={|\mu|}(\|p\|^2+\|q\|^2),\label{normM}\\
\|(p,q)^T\|^2_{{\bf O}}:&=\|(p,q)^T\|^2_{\B}+\|(p,q)^T\|^2_{\M}.\label{normO}
\end{align}
\begin{comment}
By~\eqref{normP} and~\eqref{munorm}, we have 
\begin{align*}
&a((x+y,y-x);(x,y))=\|(x,y)^T\|^2_\P+{\mu}(\|x\|^2_\Omega+\|y\|^2_\Omega).
%&a((x-y,y+x);(x,y))=\|(x,y)\|^2_P-\mu(\|x\|^2+\|y\|^2)\\
\end{align*}
\end{comment}

Using  the definitions, we have the following lemma:
\begin{lemma}\label{lem:normp}
{For $(p,q)^T\in\W$,}
\begin{equation}\label{munorm}
(p,q)\P(q,-p)^T=\mu(\|p\|^2+\|q\|^2), \quad (-q,p)\P(p,q)^T=\mu(\|p\|^2+\|q\|^2),
\end{equation}
and
\begin{align}\label{ap}
&a((p+q,q-p)^T;(p,q)^T)=\|(p,q)^T\|^2_\P+{\mu}(\|p\|^2+\|q\|^2).
%&a((p-q,q+p);(p,q))=\|(p,q)\|^2_P-\mu(\|p\|^2+\|q\|^2)\\
\end{align}
\end{lemma}

Now we introduce the subdomain extension. Given $\p_\Gamma=(p_\Gamma,q_\Gamma)^T\in\widehat{\W}_\Gamma$, 
let
\begin{equation}\label{Aextension}
\begin{bmatrix}p_I\\q_I
\end{bmatrix}=-\P^{-1}_{II}\P_{I\Gamma}\begin{bmatrix}p_\Gamma\\ q_\Gamma\end{bmatrix},
\end{equation}
{where $\P_{II},\P_{I\Gamma}$ are the fully assembled matrices of subdomain matrices $\P^{(i)}_{II},\P^{(i)}_{I\Gamma}$ defined in~\eqref{equation:dissubupl}. }
We define the $\P$-extension of $\p_\Gamma$ in $\W$ as
\begin{align}\label{Pextension}
  \p_{\P,\Gamma}=(p_{\P,\Gamma}, q_{\P,\Gamma})^T,
\end{align}
where  
\[p_{\P,\Gamma}=(p_{I},p_\Gamma)^T, \quad q_{\P,\Gamma}=(q_{I},q_\Gamma)^T.\]
%\end{align}
%and let
%\[\x_{\P,\Gamma}=(x_{P,\Gamma},q_{P,\Gamma})^T.\]

Using the subdomain extension, we define 
$$ q^T_\Gamma \widehat{B}_\Gamma p_\Gamma:=q^T_{\P,\Gamma}Bp_{\P,\Gamma}, \quad q^T_\Gamma \widehat{M}_\Gamma p_\Gamma:=q^T_{\P,\Gamma}Mp_{\P,\Gamma}$$
and
%Define
\begin{align}
%&{\bf M}=\frac{|\mu|}{\Delta t}\begin{bmatrix}
%M&{\bf 0}\\
%{\bf 0}&M
%\end{bmatrix}\label{Mdef}\\
&
\widehat{\B}_\Gamma=\begin{bmatrix}
\widehat{B}_\Gamma &{\bf 0}\\
{\bf 0}&\widehat{B}_\Gamma
\end{bmatrix},
\quad \widehat{{\bf M}}_\Gamma={|\mu|}\begin{bmatrix}
\widehat{M}_\Gamma&{\bf 0}\\
{\bf 0}&\widehat{M}_\Gamma
\end{bmatrix},
\quad \widehat{{\Z}}_\Gamma={\mu}
\begin{bmatrix}
{\bf 0}&-\widehat{M}_\Gamma\\
\widehat{M}_\Gamma&{\bf 0}
\end{bmatrix},\quad \O_\Gamma=\widehat{\B}_\Gamma+\widehat{\M}_\Gamma.\label{MGammadef}
\end{align}
%where $$ q^T_\Gamma B_\Gamma p_\Gamma:=q^T_{P,\Gamma}Bp_{P,\Gamma}, \quad q^T_\Gamma M_\Gamma p_\Gamma:=q^T_{P,\Gamma}Mp_{P,\Gamma}.$$
%Let 
%\begin{equation}\label{OdefandOGMdef}
%\O=\B+\M,\quad \O_\Gamma=\B_\Gamma+\M_\Gamma.
%\end{equation}
%Bq~\eqref{Bdefmatrip}, ~\eqref{Zdefmatrip},~\eqref{MGammadef}
%and~\eqref{OdefandOGMdef},
By~\eqref{Bdefmatrix}, ~\eqref{Zdefmatrix}, and ~\eqref{MGammadef},
for all $\p_\Gamma,{\u}_\Gamma\in\widehat{\W}_\Gamma$, we have
%we can define the following bilinear forms {for all $\p_\Gamma,{\u}_\Gamma\in\widehat{\W}_\Gamma.$}
\begin{gather*}
\langle\p_\Gamma,{\u}_\Gamma\rangle_{{\widehat{\B}}_\Gamma} = {\u}^T_{\P,\Gamma} {\bf B} {\p}_{\P,\Gamma}, \qquad \langle\p_\Gamma,{\u}_\Gamma\rangle_{\widehat{\Z}_\Gamma} = {\u}^T_{\P,\Gamma} {\bf Z}{\p}_{\P,\Gamma},\numberthis\label{lambdauBhat} \\
\langle\p_\Gamma,{\u}_\Gamma\rangle_{\widehat{\M}_\Gamma} =
{\u}^T_{\P,\Gamma}{\M}\p_{\P,\Gamma}, \qquad
\langle\p_\Gamma,{\u}_\Gamma\rangle_{{\O}_\Gamma} =
{\u}^T_{\P,\Gamma}{{\bf O}}\p_{\P,\Gamma}.
\end{gather*}

%Similarly, let 
Now, we define the sub-assembled matrices, $\widetilde B$, $\widetilde M$,
 $\widetilde B_\Gamma$, $\widetilde M_\Gamma$, $\widetilde{\P}$, $\widetilde\B$,
 $\widetilde\Z$, $\widetilde {\bf O}$, $\widetilde\B_\Gamma$,
 $\widetilde\Z_\Gamma$, and $\widetilde{\bf O}_\Gamma$, of 
%be the sub-assembled matrices of 
$B$, $M$, $\widehat{B}_{\Gamma}$, $\widehat{M}_{\Gamma}$, $\P$, $\B$, $\Z$,
${\bf O}$, $\widehat{\B}_\Gamma$,
$\widehat{\Z}_\Gamma$, and $\O_\Gamma$. Namely,
$B=\widetilde{R}^T\widetilde B \widetilde{R}$,
$M=\widetilde{R}^T\widetilde M \widetilde{R}$,  $\widehat{B}_\Gamma=\widetilde{R}^T_\Gamma\widetilde B_\Gamma \widetilde{R}_\Gamma$, $\widehat{M}_\Gamma=\widetilde{R}^T_\Gamma\widetilde M_\Gamma \widetilde{R}_\Gamma$, 
$\P=\widetilde{\R}^T\widetilde\P \widetilde{\R}$, $\B=\widetilde{\R}^T\widetilde\B \widetilde{\R}$, $
\Z=\widetilde{\R}^T\widetilde\Z \widetilde{\R}$, ${\bf
  O}=\widetilde{\R}^T{\widetilde{\bf O}} \widetilde{\R}$, 
 ${\widehat{\B}_\Gamma}=\widetilde{\R}^T_\Gamma\widetilde\B_\Gamma
 \widetilde{\R}_\Gamma$,
 ${\widehat{\Z}_\Gamma}=\widetilde{\R}^T_\Gamma\widetilde\Z_\Gamma
 \widetilde{\R}_\Gamma$, and $\widehat{{\bf O}}_\Gamma={{\widetilde{\R}^T_\Gamma\widetilde{\bf O}_\Gamma\widetilde{\R}_\Gamma}}$,
 where $\widetilde{R}$, $\widetilde{R}_\Gamma$, {{$\widetilde{\R}$, and $\widetilde{\R}_\Gamma$}} are
 the corresponding restriction operators.
 
{
Following~\eqref{adef}, for any
$(p,q)^T, (u,v)^T \in \widetilde{\W}
= \widetilde W \times \widetilde W$,
we define the bilinear form
$\widetilde{a}(\cdot,\cdot)$ by
\begin{equation}\label{atildedef}
\begin{aligned}
\widetilde{a}((p,q)^T;(u,v)^T)
&= (u,v)\widetilde{\P}(p,q)^T \\
&= (\rho\nabla p,\nabla u) + r(p,u) - \mu(q,u)+ (\rho\nabla q,\nabla v) + r(q,v) + \mu(p,v).
\end{aligned}
\end{equation}
We also define the corresponding norms
$\|(p,q)^T\|_{\widetilde{\B}}$,
$\|(p,q)^T\|_{\widetilde{\M}}$, and
$\|(p,q)^T\|_{\widetilde{\bf O}}$
%analogously to~\eqref{normP}--\eqref{normO} 
as follows:
\begin{align}
\|(p,q)^T\|^2_{\widetilde\B}:&{=(p,q)\widetilde\B(p,q)^T}=(p,q)\widetilde\P(p,q)^T\notag\\
&={\|\rho^{\frac12}\nabla p\|^2+\|\rho^{\frac12}\nabla q\|^2+r\|p\|^2+r\|q\|^2},\label{normPtilde}\\
\|(p,q)^T\|^2_{\widetilde\M}:&={|\mu|}(\|p\|^2+\|q\|^2),\label{normMtilde}\\
\|(p,q)^T\|^2_{\widetilde{\bf O}}:&=\|(p,q)^T\|^2_{\widetilde\B}+\|(p,q)^T\|^2_{\widetilde\M}.\label{normOtilde}
\end{align}
Thus, Lemma~\ref{lem:normp} extends directly to
$\widetilde{\P}$ and the associated bilinear form
$\widetilde{a}(\cdot,\cdot)$. As in ~\eqref{Pextension}, we can define the extension $\p_{\P\Gamma}$ for $\p_\Gamma=(p_\Gamma,q_\Gamma)^T \in\widetilde{\W}_\Gamma$ as follows:
\[
\p_{\P,\Gamma}=(p_{\P,\Gamma}, q_{\P,\Gamma})^T, \quad
p_{\P,\Gamma}=(p_{I}, p_{\Gamma})^T, \quad q_{\P,\Gamma}=(q_{I}, q_{\Gamma})^T,
\]
where $\begin{bmatrix}p_I\\q_I
\end{bmatrix}=-\P^{-1}_{II}\widetilde\P_{I\Gamma}\begin{bmatrix}p_\Gamma\\ q_\Gamma\end{bmatrix}$. Here, $\widetilde\P_{I\Gamma}$ is the partially assembled matrix corresponding to $\P_{I\Gamma}$ defined in~\eqref{Aextension}.
}

% \textcolor{magenta}{so that}
\begin{comment}
\begin{gather*}
B=\widetilde{R}^T\widetilde B \widetilde{R}, \qquad M=\widetilde{R}^T\widetilde M \widetilde{R}, \qquad B_\Gamma=\widetilde{R}^T_\Gamma\widetilde B_\Gamma \widetilde{R}_\Gamma, \qquad M_\Gamma=\widetilde{R}^T_\Gamma\widetilde M_\Gamma \widetilde{R}_\Gamma, \\
\B=\widetilde{\R}^T\widetilde\B \widetilde{\R}, \qquad \Z=\widetilde{\R}^T\widetilde\Z \widetilde{\R}, \qquad \O=\widetilde{\R}^T\widetilde\O \widetilde{\R}, \\
 \textcolor{magenta}{\B_\Gamma}=\widetilde{\R}^T_\Gamma\widetilde\B_\Gamma \widetilde{\R}_\Gamma, \qquad \textcolor{magenta}{\Z_\Gamma}=\widetilde{\R}^T_\Gamma\widetilde\Z_\Gamma \widetilde{\R}_\Gamma, \qquad \O_\Gamma=\widetilde{\R}^T\widetilde\O_\Gamma \widetilde{\R}.
\end{gather*}
\end{comment}
%Therefore, we can define the following bilinear forms \textcolor{magenta}{for all $\x_\Gamma,{\u}_\Gamma\in\widetilde{\W}_\Gamma$.}
Similar to \eqref{lambdauBhat}, for all $\p_\Gamma,{\u}_\Gamma\in\widetilde{\W}_\Gamma$,
we have
\begin{gather} 
%%%%%%%%%%%%
\langle\p_\Gamma,{\u}_\Gamma\rangle_{\widetilde{\B}_\Gamma}
= \u^T_{\P,\Gamma}\widetilde{\bf B} {\p}_{\P,\Gamma}, \qquad \langle\p_\Gamma,{\u}_\Gamma\rangle_{\widetilde{\bf Z}_\Gamma}
= \u^T_{\P,\Gamma}\widetilde{\bf Z}{\p}_{\P,\Gamma},\label{lambdauBwilde} \\
\langle\p_\Gamma,{\u}_\Gamma\rangle_{\widetilde{\bf M}_\Gamma}
= {\u}^T_{\P,\Gamma}\widetilde{\M}\p_{\P,\Gamma}, \qquad \langle\p_\Gamma,{\u}_\Gamma\rangle_{\widetilde{\bf O}_\Gamma}
= {\u}^T_{\P,\Gamma}\widetilde{\bf O}\p_{\P,\Gamma}.\label{lambdauMwilde}
\end{gather}
%%%%%%%%%%%%%%%%%%%%%%%%%%
%By~\eqref{Zdef}, ~\eqref{MGammadef}, and ~\eqref{lambdauBwilde},  we have 
%%%%%%%%%%%
By the definitions \eqref{normP}--\eqref{normO}, \eqref{lambdauBhat}, \eqref{normPtilde}--\eqref{normOtilde}, and \eqref{lambdauBwilde}, we can obtain the following lemma.
%%%%%%%%%%%%%%%%%%%%%%%%%%
\begin{lemma}\label{eqlambdaAu}

Given $\p_\Gamma,{\u}_\Gamma\in\widetilde{\W}_\Gamma$, we have the following relations:
\begin{align}
\langle\p_\Gamma,{\u}_\Gamma\rangle_{\widetilde{\S}_\Gamma}&=\l\p_{\P,\Gamma},\u_{\P,\Gamma}\r_{\widetilde\P}=
\langle\p_\Gamma,{\u}_\Gamma\rangle_{\widetilde{\B}_\Gamma}+
\langle\p_\Gamma,{\u}_\Gamma\rangle_{\widetilde{\Z}_\Gamma}.\end{align}
When $\p_\Gamma={\u}_\Gamma$, $\langle\p_\Gamma,\p_\Gamma\rangle_{\widetilde{\bf Z}_\Gamma}=0,$ so $\langle\p_\Gamma,\p_\Gamma\rangle_{\widetilde{\bf B}_\Gamma}=\langle\p_\Gamma,\p_\Gamma\rangle_{\widetilde{\bf S}_\Gamma},$ {and}
\begin{align*}
    \langle\p_\Gamma,\p_\Gamma\rangle_{\widetilde{\bf O}_\Gamma}=\langle\p_\Gamma,\p_\Gamma\rangle_{\widetilde{\bf B}_\Gamma}+\langle\p_\Gamma,\p_\Gamma\rangle_{\widetilde{\bf M}_\Gamma}=\langle{\p}_\Gamma,\p_\Gamma\rangle_{\widetilde{\bf S}_\Gamma}+\langle\p_\Gamma,\p_\Gamma\rangle_{\widetilde{\bf M}_\Gamma}.
\end{align*}
The same results also hold for functions and their corresponding bilinear forms in the space $\p,\u\in\widehat{\bf W}_\Gamma$.
\end{lemma}

\subsection{ Convergence analysis}
{In this subsection, we will prove our  main
  result for the convergence rate of the BDDC preconditioned  GMRES
  method.}  We denote the preconditioned operator $\bRtilde_{{\D},\Gamma}^T
\Stilde_{\Gamma}^{-1} \bRtilde_{{\D,\Gamma}} \widehat{{\bf S}}_{\Gamma}$
in~\EQ{BDDC} by $\bT$. The following theorem, proved  in \cite{eielsc}, gives the estimate of the convergence rate of the GMRES iterations.
\begin{theorem} \label{theorem:EES} Given $\p_\Gamma \in {\widehat
    {\bf W}_\Gamma}$, let $c$ and $C$
%\comment{I think in \EQ{upb}, it
%should be $C^2$ as in reference [7]. I also used $C^2$ at the
%beginning. Is it OK?}
 be two positive parameters such that
 \begin{align*}
    c \left< \p_\Gamma , \p_\Gamma \right>_\SGS& \leq   \left< \p_\Gamma , \bT \p_\Gamma \right>_\SGS, \\
    \left< \bT  \p_\Gamma , \bT \p_\Gamma \right>_\SGS & \leq  C^2
    \left< \p_\Gamma , \p_\Gamma \right>_\SGS.
  \end{align*}
  \begin{comment}
\begin{eqnarray}
\label{equation:lowb}
c \left< \p_\Gamma , \p_\Gamma \right>_\SGS& \leq &  \left< \p_\Gamma , \bT \p_\Gamma \right>_\SGS, \\
\label{equation:upb} \left< \bT  \p_\Gamma , \bT \p_\Gamma \right>_\SGS & \leq & C^2
\left< \p_\Gamma , \p_\Gamma \right>_\SGS.
\end{eqnarray}
  \end{comment}
Then
$$
\frac{\| r_m \|_\SGS}{\| r_0 \|_\SGS} \leq \left( 1 -
\frac{c^2}{C^2} \right)^{m/2},
$$
where $r_m$ is the residual  of the GMRES iteration at iteration $m$.
\end{theorem}

{We first state two assumptions that are used in our analysis. The first concerns the choice of sufficient primal constraints in the BDDC algorithms, while the second specifies the regularity requirements for the corresponding dual problems.}

%\m{In the following subsections, we introduce some bilinear forms, the related norms, and subdomain extensions. Then, lower and upper bounds are given for the preconditioned GMRES algorithms.}

\begin{assumption}\label{assumption_primal}
The primal constraints in the BDDC algorithm consist of vertex and
edge average degrees of freedom.
\end{assumption}

{Next, we introduce the following problem, which can be viewed
as the dual problem of the original system~\eqref{step2eq}
and will be used in the subsequent dual argument. }
\begin{equation}\label{dualeq}
\left\{
\begin{aligned}
- \nabla \cdot (\rho \nabla p) +  r p + \mu q &=f, \quad p \in H^1_0(\Omega), \\
-\nabla \cdot (\rho \nabla q) + r q - \mu p &=g, \quad q \in H^1_0(\Omega),
\end{aligned}
\right.
\end{equation}
{where $f,g\in L^2(\Omega)$.}
{Following~\cite{leykekhman_supg, grisvard_nonsmooth, fromm_greenpotentials}
and~\cite[Lemma~2.2]{brenner2020multigrid}, %and %using~\eqref{dualeq},
we make the following assumption:} %obtain the following lemma.} 
\begin{assumption}\label{H2regularity}
We assume that the solution $(p,q)$ of the dual problem \eqref{dualeq} %the regularity of solutions $(p,q)$ for \eqref{dualeq} belong to $H^2(\Omega)\times H^2(\Omega)$ and 
satisfies
\begin{align*}
\gamma_l |p|_{H^2}+\gamma_l |q|_{H^2}\leq C(\|f\|+\|g\|).
\end{align*}
%\end{lemma}
\end{assumption}
%\jin{
\begin{remark} We note that the $H^2$-regularity of the dual problem is not essential for our analysis. When the dual problem has regularity weaker than $H^2$, the analysis still holds, but yields weaker estimates.
\end{remark}

We define several useful constants
\begin{eqnarray}\label{equation:constants}
  &&C^2_{ED}=\left(1+\min\left\{\frac{H^2}{\gamma_l}\left(\sqrt{r}+\frac{|\mu|}{\sqrt
              r}\right)^2,{\bigg(1+\frac{|\mu|}{r}\bigg)^2}\right\}\right)\bigg(1+\log
              \frac Hh\bigg)^2;\nonumber\\
 && C^2_{ED,M}=\bigg(1+\min\left\{\sqrt{|\mu|}\frac{H}{\sqrt{\gamma_l}},\frac{\sqrt{|\mu|}}{\sqrt{r}}\right\}\bigg)^2C^2_{ED};\nonumber\\
  &&c_b = \sqrt{|\mu|}\frac{H}{\sqrt{\gamma_l}}C_{ED};\nonumber\\
  &&C_M=C\frac{\sqrt{\gamma_u}}{\sqrt\gamma_l},
\end{eqnarray}
where $C$ is a positive constant independent of all parameters.

We also require that $H$ satisfies the following assumption:

\begin{assumption}\label{ulboundsassum}
The subdomain size $H$ is sufficiently small
such that
\[
((C_0+1)C_M+C_3)c_b\leq \frac{1}{4},
\]
where $C_M$ and $c_b$ are defined in \EQ{constants}.
%is a positive constant independent of
%$H$, $h$, $\mu$, and $r$, defined in Lemma~\ref{wxerror},
%and
$C_0$ and $C_3$ are positive constants independent
of all parameters, defined in Lemma~\ref{Chigamma}.
\end{assumption}

The following theorem is our main result for the convergence of our
BDDC preconditioned 
GMRES algorithm.

\begin{theorem}\label{bigresultlemma}
  Under Assumptions \ref{assumption_primal}, \ref{H2regularity},
  \ref{ulboundsassum}, given $\p_\Gamma \in {\widehat {\bf
      W}_\Gamma}$, %when $H$ is sufficiently small,
  we have
    \begin{align*}
        \langle{\bf T}\p_\Gamma,{\bf
      T}{\p}_\Gamma\rangle_{{\O}_\Gamma} &\leq
                                           C^2_u\l\p_\Gamma,\p_\Gamma\r_{\O_\Gamma},
    \\%\textcolor{magenta}{\text{ and }}\\%\label{ZL22tilde},
        c_{l}\langle\p_\Gamma,\p_\Gamma\rangle_{\O_\Gamma} &\leq  \l\p_\Gamma,{\bf T}\p_\Gamma\r_{\O_\Gamma},
    \end{align*}
    where $C_u=CC_{ED,M}^2$ and $0<c_l<1$. 
%    {The constants $C_u$ and $c_l$ are defined in Lemmas
 %     \ref{upperbbound} and \ref{cl}, respectively.}   
\end{theorem}

\begin{comment}
\begin{assp}\label{assump:onWtilde} {\color{red} For each subdomain edge $\E^k$}, 
one edge average is contained in the coarse level primal subspace
$\Lhat_{\Pi}$ to ensure that for two subdomains $\Omega_i$ that  share
${\E^k}$, $w\in \Wtilde$ 
$$
\int_{{\E^k}} w^{(i)} ~ds
$$
are the same.
\end{assp}

\begin{assp}\label{assump:onsubdomainshape}
Each subdomain $\Omega_i$ is triangular or
quadrilateral and
these
subdomains form a shape regular coarse mesh of $\Omega$.
\end{assp}

Under Assumption \ref{assump:onsubdomainshape}, let $\What_H$ be the
continuous linear %, bilinear, or trilinear 
finite
element space on the coarse subdomain mesh,  and $I_H$ be the
finite element interpolation operator into $\What_H$. 
Bramble-Hilbert lemma,  cf.~\cite[Theorem 2.3]{1xu},  gives the
following result
\begin{lemma}
\label{lemma:WHapproximation} There exists a constant $C$, such that
for all $u \in H^2(\Omega_i)$, $i = 1, 2, ..., N$, $\| u - I_H u
\|_{H^t(\Omega_i)} \leq C H^{2-t} | u |_{H^2(\Omega_i)}$, where $t =
0, 1, 2$.
\end{lemma}

\end{comment} 
The proof of our main theorem utilizes different estimates. {The first type of estimate required is related to the average operator.} Given $\p_\Gamma \in \widetilde{\bf W}_{\Gamma}$, we define the average operator to be ${\bf E}_{{\bf D}}  \p_\Gamma = \bRtildeG \bRtilde^T_{{\D},\Gamma} \bm \p_\Gamma\in {\widetilde {\bf W}_\Gamma}$, which computes the average value of $\bm\p_\Gamma$ across the subdomain interface $\Gamma$ and puts the average back. The following lemma provides the required average operator estimates.

%\textcolor{magenta}{The following lemma will be used, among other things, to prove Lemma \ref{upperbbound}, which shows the upper bound of the rate of convergence of the GMRES iterations.}
\begin{lemma}\label{CED}
{Under Assumptions \ref{assumption_primal},} given $\p_\Gamma=(p_\Gamma,y_\Gamma)^T\in\widetilde{\bf W}_\Gamma$,  we have %the following estimates for the average operator:
\begin{align}
&\|{\bf E}_{\bf D}{\bm\p}_\Gamma\|_{\widetilde\S_\Gamma}\leq CC_{ED}\|{\bf p}_\Gamma\|_{\widetilde\S_\Gamma}, \label{eq:CED1} \\
%&\|{\bf E}_{\bf D}{\bm\p}_\Gamma\|_{\widetilde{\bf O}_\Gamma}\leq C\|{\bf p}_\Gamma\|_{\widetilde{\bf O}_\Gamma}+\left(1+H \right)\|{{\bf p}_\Gamma-\E_\D{\bf p}_\Gamma}\|_{\widetilde\S_\Gamma}, \label{eq:CED2} \\
%&\|{\bf E}_{\bf D}{\bm\p}_\Gamma\|_{\widetilde{\bf O}_\Gamma}\leq C\|{\bf p}_\Gamma\|_{\widetilde{\bf O}_\Gamma}+C\|{{\bf p}_\Gamma-\E_\D{\bf p}_\Gamma}\|_{\widetilde\S_\Gamma}, \label{eq:CED2} \\
&\|{\bf E}_{\bf D}{\bm\p}_\Gamma\|_{\widetilde{\bf O}_\Gamma}\leq CC_{ED,M}\|{\bf p}_\Gamma\|_{\widetilde{\bf O}_\Gamma}, \label{eq:CED3}
\end{align}
where $C_{ED}$ and $C_{ED,M}$ are defined in \EQ{constants}.
%{$C^2_{ED}=\left(1+\min\left\{\frac{H^2}{\gamma_l}\left(\sqrt{r}+\frac{|\mu|}{\sqrt r}\right)^2,{\bigg(1+\frac{|\mu|}{r}\bigg)^2}\right\}\right)\bigg(1+\log \frac Hh\bigg)^2$, and 
%{$C^2_{ED,M}=\bigg(1+\min\left\{\sqrt{|\mu|}\frac{H}{\sqrt{\gamma_l}},\frac{\sqrt{|\mu|}}{\sqrt{r}}\right\}\bigg)^2C^2_{ED}$}.}
\end{lemma}

% \textcolor{magenta}
{In addition to the average operator estimates, we also require estimates for $\w_\Gamma$ and $\z_\Gamma$, where,} given $\p_\Gamma\in\widehat{\W}_\Gamma$,
\begin{equation}\label{wzdef}
\w_\Gamma=\widetilde{\S}^{-1}_\Gamma\widetilde{\R}_{\D,\Gamma}\widehat{\S}_\Gamma\p_\Gamma,
\quad
\z_\Gamma=\widetilde{\M}^{-1}_\Gamma\widetilde{\bf R}_{\D,\Gamma}{\widehat{\M}}_\Gamma\p_\Gamma.
\end{equation}
By the definitions, we have
\begin{equation}\label{wp}
  \bT\p_\Gamma=\widetilde{\R}^T_{\D,\Gamma}\w_\Gamma, \quad \|\w_\Gamma\|^2_{\widetilde{\B}_\Gamma}=\l\p_\Gamma,\bT\p_\Gamma\r_{\widehat{\S}_\Gamma}.
    \end{equation}
    The second equation in \eqref{wp} is due to the fact that
    \[\|\w_{\Gamma}\|^2_{\widetilde\B_\Gamma}=\|\w_{\Gamma}\|^2_{\widetilde\S_\Gamma}=\w^T_{\Gamma}\widetilde\S_\Gamma\w_{\Gamma}
=\w^T_{\Gamma}\widetilde\S_\Gamma\widetilde\S^{-1}_\Gamma\widetilde\R_{\D,\Gamma}\widehat{\S}_\Gamma\p_\Gamma
=\l\p_\Gamma, \widetilde\R^T_{\D,\Gamma}\w_{\Gamma}\r_{\widehat{\S}_\Gamma}
=\l\p_\Gamma, {\bf T}\p_{\Gamma}\r_{\widehat{\S}_\Gamma}.\]
We now have the following lemma.
%\textcolor{magenta}{Now, we can prove some important estimates that will be particularly relevant in Lemmas \ref{upperbbound} and \ref{cl}.}
\begin{lemma}\label{Chigamma}
  % Let $\x_\Gamma\in{\W}_\Gamma$ and
  { %If $H$ is sufficiently small,
 Under Assumptions \ref{assumption_primal} and \ref{H2regularity},} 
  %Denote
%$\z_\Gamma=\widetilde{\M}^{-1}_\Gamma\widetilde{\bf
%R}_{\D,\Gamma}{\M}_\Gamma\x_\Gamma$. Then
  we have %the following estimates.
\begin{align}
\l\w_\Gamma,\z_\Gamma-
\widetilde{\R}_\Gamma \p_\Gamma\r_{\widetilde\M_\Gamma}&\leq {C_3}c_b{{\|\p_\Gamma\|_{\widehat{\M}_\Gamma}}}\|{\bf w}_\Gamma\|_{\widetilde{\S}_\Gamma}\label{wlambdaL1},\\
\l\p_\Gamma, {\bf T}\p_{\Gamma}-\p_{\Gamma}\r_{\Z_\Gamma}&\leq {C_0C_M}c_b\|\p_\Gamma\|_{\O_\Gamma}\|\w_\Gamma\|_{\widetilde{\bf O}_\Gamma},\label{wlambdaL2}\\
\|\w_\Gamma-\widetilde{\R}_\Gamma\p_{\Gamma}\|_{\widetilde\M_\Gamma}
&\leq {C_M}c_b\|\w_\Gamma\|_{\widetilde{{\bf O}}_{\Gamma}} , %\text{ and}
\label{wlambdaL3}\\
|\langle\w_\Gamma,\widetilde{\R}_\Gamma{\p}_\Gamma-\w_\Gamma\rangle_{\widetilde{\Z}_\Gamma}|&\leq 
{C_M}c_b\|\w_\Gamma\|^2_{\widetilde{{\bf O}}_\Gamma},
\label{wlambdaL4}
\end{align}
%where $C_M=\gamma_l H\beta^{-\frac14}C_{ED},C_Z=\gamma_l\alpha_2, c_3=\gamma_l\alpha_1, c_4=\gamma_u\alpha_1$. $\alpha_1,\alpha_2$ are defined in Lemma~\ref{wdnormS}, $\gamma_l,\gamma_u$ are defined in Lemma~\ref{norm2estimeteAdAgamma1} and Lemma~\ref{ZNL2estimatetilde}.
where
%$c_b = \sqrt{\mu}\frac{H}{\sqrt{\gamma_l}}C_{ED}$,
%with $C_{ED}$ defined in Lemma~\ref{CED}.
%$C_M$ is a  positive constant independent of
%$H$, $h$, $r$, and $\mu$, defined in
%Lemmas~\ref{wxerror}.
$C_M$ and $c_b$ are defined in \EQ{constants}. 
{$C_0$ and $C_3$ are positive constants independent of all parameters.}
\end{lemma}

%\textcolor{magenta}
{We will prove Lemmas \ref{CED} and \ref{Chigamma} in Section \ref{lemmaproof}. For now, we will use the estimates from these lemmas to prove Theorem \ref{bigresultlemma}, which we will split into two separate lemmas. The first lemma corresponds to the upper bound, and the second corresponds to the lower bound.}
\begin{comment}
\jin{
To establish these bounds, we impose the following assumption.
\begin{assumption}\label{ulboundsassum}
We assume that the subdomain size $H$ is sufficiently small
such that
\[
((C_0+1)C_M+C_3)c_b\leq \frac{1}{4},
\]
where $C_M$ is a positive constant independent of
$H$, $h$, $\mu$, and $r$, defined in Lemma~\ref{wxerror},
and $C_0$ and $C_3$ are positive constants independent
of all parameters, defined in Lemma~\ref{Chigamma}.
\end{assumption}
}
\end{comment}

\begin{lemma}\label{upperbbound}(Upper bound for $C_u$)
{Under Assumptions \ref{assumption_primal}, \ref{H2regularity},
  \ref{ulboundsassum},} given $\p_\Gamma\in {\widehat {\bf
    W}_\Gamma}$, %when $H$ is sufficiently small,
we have
\begin{align*}
\langle{\bf T}\p_\Gamma,{\bf T}{\p}_\Gamma\rangle_{{\O}_\Gamma} &\leq C^2_u\l\p_\Gamma,\p_\Gamma\r_{\O_\Gamma},%\label{ZL22tilde},
\end{align*}
where %$C_u=C\frac{{C}^2_{ED,M}}{1-C^2_1c_b^2-C^2_2c_b^2}$. 
{$C_u=CC^2_{ED,M}$},
{$C$ is a positive constant independent of all parameters,}
{{and $C_{ED,M}$ is defined in \EQ{constants}}}.
\end{lemma}
\begin{proof}
  By %~\eqref{normO}
  Lemma~\ref{eqlambdaAu} and \eqref{wlambdaL3}, we have
\begin{align*}
\|\w_\Gamma\|^2_{\widetilde{\bf O}_\Gamma}&= \|\w_\Gamma\|^2_{\widetilde\B_\Gamma}+\|\w_\Gamma\|^2_{\widetilde\M_\Gamma}\leq 
\|\w_\Gamma\|^2_{\widetilde\B_\Gamma}+{2}\|\w_\Gamma-\widetilde\R_\Gamma\p_\Gamma\|^2_{\widetilde\M_\Gamma}+{2}\|\widetilde\R_\Gamma\p_\Gamma\|^2_{\widetilde\M_\Gamma}\\
&\leq\|\w_\Gamma\|^2_{\widetilde\B_\Gamma}+{2C^2_M}c_b^2\|\w_\Gamma\|^2_{\widetilde{{\bf O}}_\Gamma}+{2} \|\p_\Gamma\|^2_{\widehat{\M}_\Gamma}. 
\end{align*}
% When $H$ is sufficiently small,
{By Assumption~\ref{ulboundsassum}, we have
$C_M^2c^2_b\leq \frac14$. Therefore,}
\begin{equation}\label{wBestimate}
\|\w_\Gamma\|^2_{\widetilde {\bf O}_\Gamma}\leq 2\big(\|\w_\Gamma\|^2_{\widetilde\B_\Gamma}+{2}\|\p_\Gamma\|^2_{\widehat{\M}_\Gamma}\big).
\end{equation}
Also, by \eqref{wp} and Lemma~\ref{eqlambdaAu}, we have
\begin{equation}\label{wBTM}
\begin{aligned}
\|\w_{\Gamma}\|^2_{\widetilde\B_\Gamma}%&=\|\w_{\Gamma}\|^2_{\widetilde\S_\Gamma}=\w^T_{\Gamma}\widetilde\S_\Gamma\w_{\Gamma}
%=\w^T_{\Gamma}\widetilde\S_\Gamma\widetilde\S^{-1}_\Gamma\widetilde\R_{\D,\Gamma}\widehat{\S}_\Gamma\p_\Gamma
%=\l\p_\Gamma, \widetilde\R^T_{\D,\Gamma}\w_{\Gamma}\r_{\widehat{\S}_\Gamma}\\
&=\l\p_\Gamma, {\bf T}\p_{\Gamma}\r_{\widehat{\S}_\Gamma}=\l\p_\Gamma, {\bf T}\p_{\Gamma}\r_{\widehat{\B}_\Gamma}
+\l\p_\Gamma, {\bf T}\p_{\Gamma}-\p_{\Gamma}\r_{\widehat{\Z}_\Gamma}\\
&\leq \|\p_\Gamma\|_{\widehat{\B}_\Gamma}\|{\bf T}\p_\Gamma\|_{\widehat{\B}_\Gamma}+ {C_0C_M}c_b\|\p_\Gamma\|_{\O_\Gamma} \|\w_\Gamma\|_{\widetilde {\bf O}_\Gamma}\\
&\leq  \|\p_\Gamma\|_{\O_\Gamma}\|{\bf T}\p_\Gamma\|_{\O_\Gamma}+\|\p_{\Gamma}\|^2_{\O_\Gamma}+{\frac{C^2_0C^2_Mc_b^2}{4}}\|\w_\Gamma\|{^2}_{\widetilde{\bf
    O}_\Gamma}\\
&\leq \|\p_\Gamma\|_{\O_\Gamma}\|{\bf T}\p_\Gamma\|_{\O_\Gamma}+\|\p_\Gamma\|^2_{\O_\Gamma}+
{\frac12}\big(\|\w_\Gamma\|^2_{\widetilde\B_\Gamma}+2\|\p_\Gamma\|^2_{\widehat{\M}_\Gamma}\big),
\end{aligned}
\end{equation}
where we use the fact that  $\widehat{\Z}_\Gamma$ is skew-symmetric for the second
equality, \eqref{wlambdaL2} for the first inequality, Young's
inequality for the second inequality, {and Assumption~\ref{ulboundsassum}, which ensures that
$C_0^2C_M^2c_b^2\leq \frac14$, together with
\eqref{wBestimate}, for the last inequality.}

\begin{comment}
Therefore, $H$ is   small enough such that
$C_Z\frac{c_b^2}{1-C^2_1c_b^2}$ is small, we have
\begin{align}
(1-C_Z\frac{c_b^2}{1-C^2_1c_b^2})\|\w_{\Gamma}\|^2_{\widetilde\B_\Gamma}&\leq \|\p_\Gamma\|_{\O_\Gamma}\|{\bf T}\p_\Gamma\|_{\O_\Gamma}+{\frac{C_Z}{4}}\|\p_\Gamma\|^2_{{\O}_\Gamma}\nonumber\\
  \implies \|\w_{\Gamma}\|^2_{\widetilde\B_\Gamma}&\leq\frac{1-C^2_1c_b^2}{1-C^2_1c_b^2-C_Z c_b^2} \left(\|\p_\Gamma\|_{\O_\Gamma}\|{\bf T}\p_\Gamma\|_{\O_\Gamma}+{\frac{C_Z}{4}}\|\p_\Gamma\|^2_{{\O}_\Gamma}\right).\label{wgbestimate}
\end{align}
\end{comment}

{ Therefore, 
  \begin{align}
\frac12\|\w_{\Gamma}\|^2_{\widetilde\B_\Gamma}&\leq \|\p_\Gamma\|_{\O_\Gamma}\|{\bf T}\p_\Gamma\|_{\O_\Gamma}+{2}\|\p_\Gamma\|^2_{{\O}_\Gamma}\nonumber\\
  \implies \|\w_{\Gamma}\|^2_{\widetilde\B_\Gamma}&\leq 2\left(\|\p_\Gamma\|_{\O_\Gamma}\|{\bf T}\p_\Gamma\|_{\O_\Gamma}+{2}\|\p_\Gamma\|^2_{{\O}_\Gamma}\right).\label{wgbestimate}
\end{align}
  }

Now, since
\begin{align*}
\langle {\bf T}\p_{\Gamma}, {\bf T}\p_{\Gamma} \rangle_{\O_{\Gamma}} &= \langle \widetilde{\R}^T_{\D,\Gamma} \widetilde{\S}_{\Gamma}^{-1} \widetilde{\R}_{\D,\Gamma} \widehat{\S}_{\Gamma} \p_{\Gamma}, \widetilde{\R}^T_{\D,\Gamma} \widetilde{\S}_{\Gamma}^{-1} \widetilde{\R}_{\D,\Gamma} \widehat{\S}_{\Gamma} \p_{\Gamma} \rangle_{{\O}_{\Gamma}} \\
&= \langle \E_{\D}\w_{\Gamma}, \E_{\D}\w_{\Gamma}    \rangle_{\widetilde{{\bf O}}_{\Gamma}}= \|\E_{\D}\w_{\Gamma}\|_{\widetilde{{\bf O}}_{\Gamma}}^2,
\end{align*}
we have
\begin{comment}
\begin{align*}
&\|{\bf
                 T}\p_\Gamma\|^2_{\O_\Gamma}=\|\E_{\D}\w_{\Gamma}\|_{\widetilde{{\bf
                 O}}_{\Gamma}}^2\leq
                 C{C}^2_{ED,M}\|\w_{\Gamma}\|^2_{\widetilde{\bf O}_\Gamma}\leq \frac{C{C}^2_{ED,M}}{1-C^2_1c_b^2}\big(\|\w_\Gamma\|^2_{\widetilde\B_\Gamma}+\|\p_\Gamma\|^2_{\widehat{\M}_\Gamma}\big)\\
&\leq C\frac{{C}^2_{ED,M}}{1-C^2_1c_b^2}\frac{1-C^2_1c_b^2}{1-C^2_1c_b^2-C_Zc_b^2} (\|\p_\Gamma\|_{\O_\Gamma}\|{\bf T}\p_\Gamma\|_{\O_\Gamma}+\frac{C_Z}{4}\|\p_\Gamma\|^2_{{\O}_\Gamma})
+C\frac{{C}^2_{ED,M}}{1-C^2_1c_b^2}\|\p_\Gamma\|^2_{{\O}_\Gamma},
\end{align*}
\end{comment}
{\begin{align*}
&\|{\bf
                 T}\p_\Gamma\|^2_{\O_\Gamma}=\|\E_{\D}\w_{\Gamma}\|_{\widetilde{{\bf
                 O}}_{\Gamma}}^2\leq
                 C{C}^2_{ED,M}\|\w_{\Gamma}\|^2_{\widetilde{\bf O}_\Gamma}\leq {C{C}^2_{ED,M}}\big(\|\w_\Gamma\|^2_{\widetilde\B_\Gamma}+\|\p_\Gamma\|^2_{\widehat{\M}_\Gamma}\big)\\
&\leq C{{C}^2_{ED,M}}({2}\|\p_\Gamma\|_{\O_\Gamma}\|{\bf T}\p_\Gamma\|_{\O_\Gamma}+{4}\|\p_\Gamma\|^2_{{\O}_\Gamma})
+C{{C}^2_{ED,M}}\|\p_\Gamma\|^2_{{\O}_\Gamma},
\end{align*}}
where the first inequality follows from~Lemma~\ref{CED}, the second inequality follows from~\eqref{wBestimate}, and the last inequality follows from~{\eqref{wgbestimate}}.
Therefore, by Young's inequality we have 
\begin{comment}
\begin{align*}
\|{\bf
  T}{\p}_\Gamma\|^2_{{\O}_\Gamma}&
                                                                        \leq
                                                                         C\bigg(\bigg(\frac{{C}^2_{ED,M}}{1-C^2_1c_b^2-C^2_2c_b^2}\bigg)^2+\frac{{C}^2_{ED,M}}{1-C^2_1c_b^2-C^2_2c_b^2}\bigg)\|\p_\Gamma\|^2_{\O_\Gamma}\\
  % \leq C\bigg(\bigg(\textcolor{magenta}{\frac{{C}^2_{ED,M}}{1-C^2_1c^2}\frac{1-C_Mc^2}{1-C_Mc^2-C_Zc^2} }\bigg)^2+\frac{{C}^2_{ED,M}}{1-C^2_1c_b^2-C^2_2c_b^2}\bigg)\|\x_\Gamma\|^2_{\O_\Gamma}\\
&\leq C\bigg(\frac{{C}^2_{ED,M}}{1-C^2_1c_b^2-C^2_2c_b^2}\bigg)^2\|\p_\Gamma\|^2_{{\O}_\Gamma}:=C^2_u\|\p_\Gamma\|^2_{\O_\Gamma}.
\end{align*}
\end{comment}
{\begin{align*}
\|{\bf  T}{\p}_\Gamma\|^2_{{\O}_\Gamma}& \leq C{{C}^4_{ED,M}}\|\p_\Gamma\|^2_{\O_\Gamma}:=C^2_u\|\p_\Gamma\|^2_{\O_\Gamma}.
%&\leq C\bigg(\frac{{C}^2_{ED,M}}{1-C^2_1c_b^2-C^2_2c_b^2}\bigg)^2\|\p_\Gamma\|^2_{{\O}_\Gamma}:=C^2_u\|\p_\Gamma\|^2_{\O_\Gamma}.
\end{align*}}

\end{proof}

\begin{remark}\label{remark:upper}
  Due to the different structure of our nonsymmetric system from that
  in \cite{TZOseen2022} (Remark \ref{remark:structure}),
  $\|\w_{\Gamma}\|^2_{\widetilde{\bf O}_\Gamma}\neq \l
  \p_\Gamma, {\bf T}\p_\Gamma\r_{\O_\Gamma}$.  Therefore, the additional estimates in
  \eqref{wBestimate} and \eqref{wgbestimate} are required. 
\end{remark}

\begin{lemma}\label{cl}(lower bound for $c_l$)
{Under Assumptions \ref{assumption_primal}, \ref{H2regularity},
  \ref{ulboundsassum},} for any  $\p_\Gamma\in\widehat{\bf W}_\Gamma$,
% when $H$ is sufficiently small,
we have 
\begin{align*}
c_{l}\langle\p_\Gamma,\p_\Gamma\rangle_{\O_\Gamma}\leq  \l\p_\Gamma,{\bf T}\p_\Gamma\r_{\O_\Gamma},
\end{align*}
%where $c_b$ is defined in Lemma~\ref{Chigamma}.  %$\jin{$C_3=C_M+C_Z+C$, where $C_M$ and $C_Z$ are constants
%independent of $H$, $h$, $r$ and $\mu$, defined in~Lemma~\ref{wxerror} and~Lemma~\ref{HTxdiffererence}. 
{where $0<c_l<1$ is a constant independent of all parameters.}

\end{lemma}

\begin{proof}
  Recall the definitions of $\w_\Gamma$ and $\z_\Gamma$ given in
  \eqref{wzdef}. We have 
  \begin{equation}\label{l1}
\langle\w_\Gamma,\widetilde{\R}_\Gamma\p_\Gamma\rangle_{\widetilde{\S}_\Gamma}=\p^T_\Gamma(\widetilde{\R}_\Gamma)^T\widetilde{\S}_\Gamma\w_\Gamma
=\p^T_\Gamma(\widetilde{\R}_\Gamma)^T\widetilde{\S}_\Gamma\widetilde{\S}^{-1}_\Gamma\widetilde{\R}_{\D,\Gamma}\widehat\S_\Gamma\p_\Gamma
=\langle\p_\Gamma,\p_\Gamma\rangle_{\widehat{\S}_\Gamma},\end{equation}
\begin{equation}\label{l2}
  \langle \w_\Gamma,
               \widetilde{\R}_\Gamma\p_\Gamma\rangle_{\widetilde{\bf O}_\Gamma}\leq
               \|\w_\Gamma\|_{\widetilde{\bf O}_\Gamma}\|
               \widetilde{\R}_\Gamma\p_\Gamma\|_{\widetilde{\bf O}_\Gamma}\leq
               \frac12
               \left(\|\w_\Gamma\|_{\widetilde{\bf O}_\Gamma}^2+\|\p_\Gamma\|^2_{\O_\Gamma}\right),\end{equation}
             and
               \begin{align}
\l\p_\Gamma,{\bf T}\p_\Gamma\r_{\widehat{\M}_\Gamma}&=\left(\bT\p_\Gamma\right)^T\widehat{\M}_\Gamma\p_\Gamma=\p^T_\Gamma{\widehat{\M}}^T_\Gamma \bT\p_\Gamma=\p^T_\Gamma{\widehat{\M}}_\Gamma \widetilde{\bf R}^T_{\D,\Gamma}\widetilde{\S}^{-1}_\Gamma\widetilde{\bf R}_{\D,\Gamma}{\widehat\S}_\Gamma\p_\Gamma \nonumber\\
&=\left(\p^T_\Gamma{\widehat{\M}}_\Gamma \widetilde{\bf R}^T_{\D,\Gamma}\widetilde{\M}_\Gamma^{-1}\right)\widetilde{\M}_\Gamma\left(\widetilde{\S}^{-1}_\Gamma\widetilde{\bf R}_{\D,\Gamma}{\widehat\S}_\Gamma\p_\Gamma\right)=\l{\bf w}_\Gamma,{\bf z}_\Gamma\r_{\widetilde{\M}_\Gamma}.\label{l3}
               \end{align}
%We recall ${\z}_\Gamma=\widetilde{\M}^{-1}_\Gamma\widetilde{\bf
 % R}_{\D,\Gamma}{\M}_\Gamma\x_\Gamma$ defined in \eqref{wzdef}.

Using Lemma~\ref{eqlambdaAu}, \eqref{l1}, and \eqref{l2},  we have 
\begin{align*}
\langle\p_\Gamma,\p_\Gamma\rangle_{{\O}_\Gamma}&=\langle\p_\Gamma,\p_\Gamma\rangle_{\widehat{\B}_\Gamma}+
\langle\p_\Gamma,\p_\Gamma\rangle_{\widehat{\M}_\Gamma}
=\langle\p_\Gamma,\p_\Gamma\rangle_{\widehat{\S}_\Gamma}+\langle\p_\Gamma,\p_\Gamma\rangle_{\widehat{\M}_\Gamma}=\langle\w_\Gamma,\widetilde{\R}_\Gamma\p_\Gamma\rangle_{\widetilde{\S}_\Gamma}
+\langle\p_\Gamma,\p_\Gamma\rangle_{\widehat{\M}_\Gamma}\\
&=\langle \w_\Gamma,
                                                             \widetilde{\R}_\Gamma\p_\Gamma\rangle_{\widetilde{\bf O}_\Gamma}-\langle \w_\Gamma, \widetilde{\R}_\Gamma\p_\Gamma\rangle_{\widetilde{\M}_\Gamma}+\langle\w_\Gamma,\widetilde{\R}_\Gamma{\p}_\Gamma\rangle_{\widetilde{\Z}_\Gamma}
+\langle\widetilde{\R}_\Gamma\p_\Gamma,\widetilde{\R}_\Gamma\p_\Gamma\rangle_{\widetilde{\M}_\Gamma}\\
&=\langle \w_\Gamma,
                                                                                                         \widetilde{\R}_\Gamma\p_\Gamma\rangle_{\widetilde{\bf O}_\Gamma}-\langle \w_\Gamma-\widetilde{\R}_\Gamma\p_\Gamma,\widetilde{\R}_\Gamma\p_\Gamma\rangle_{\widetilde{\M}_\Gamma}+\langle\w_\Gamma,\widetilde{\R}_\Gamma{\p}_\Gamma-\w_\Gamma\rangle_{\widetilde{\Z}_\Gamma}
\\
&\leq \frac12\|\w_\Gamma\|^2_{\widetilde{{\bf O}}_\Gamma}+\frac12\|\p_\Gamma\|^2_{\O_\Gamma}-\langle \w_\Gamma-\widetilde{\R}_\Gamma\p_\Gamma,\widetilde{\R}_\Gamma\p_\Gamma\rangle_{{\widetilde{\bf M}_\Gamma}}+\langle\w_\Gamma,\widetilde{\R}_\Gamma{\p}_\Gamma-\w_\Gamma\rangle_{\widetilde{\Z}_\Gamma}.
\end{align*}
Therefore,
\begin{align}\label{lambdawgamma}
\l\p_\Gamma,\p_\Gamma\r_{{\O}_\Gamma}
&\leq \|\w_\Gamma\|^2_{\widetilde{{\bf O}}_\Gamma}
+{2}|\langle \w_\Gamma-\widetilde{\R}_\Gamma\p_\Gamma,\widetilde{\R}_\Gamma\p_\Gamma\rangle_{\widetilde{\M}_\Gamma}|+{2}|\langle\w_\Gamma,\widetilde{\R}_\Gamma{\p}_\Gamma-\w_\Gamma\rangle_{\widetilde{\Z}_\Gamma}
|.
\end{align}
%In order to estimate $\|\x_\Gamma\|_{\M_\Gamma}$, we need to estimate
%$\|\w_\Gamma\|_{\widetilde\M_\Gamma}$ first. Define

Using
\eqref{wp} and \eqref{l3}, we have %, by the fact that 
\begin{align*}
\l\w_\Gamma,\w_\Gamma\r_{\widetilde{{\bf O}}_\Gamma}
&=\l\w_\Gamma,\w_\Gamma\r_{\widetilde{\B}_\Gamma}+\l\w_\Gamma,\w_\Gamma\r_{\widetilde{\M}_\Gamma}
=\l\p_\Gamma,\Tb\p_\Gamma\r_{\widehat\S_\Gamma}+\l\w_\Gamma,\w_\Gamma\r_{\widetilde{\M}_\Gamma}\\
&=\l\p_\Gamma,\Tb\p_\Gamma\r_{\O_\Gamma}-\l\p_\Gamma,\Tb\p_\Gamma\r_{\widehat{\M}_\Gamma}
+\l\p_\Gamma,\Tb\p_\Gamma\r_{\widehat{\Z}_\Gamma}+\l\w_\Gamma,\w_\Gamma\r_{\widetilde{\M}_\Gamma}\\
&=\l\p_\Gamma,\Tb\p_\Gamma\r_{\O_\Gamma}+\l\p_\Gamma,\Tb\p_\Gamma\r_{\widehat{\Z}_\Gamma}-\l\w_\Gamma,\z_\Gamma-\w_\Gamma\r_{\widetilde{\M}_\Gamma}\\
&=\l\p_\Gamma,\Tb\p_\Gamma\r_{\O_\Gamma}+\l\p_\Gamma,\Tb\p_\Gamma-\p_\Gamma\r_{\widehat{\Z}_\Gamma}-\l\w_\Gamma,\z_\Gamma-\w_\Gamma\r_{\widetilde{\M}_\Gamma}\\
&=\l\p_\Gamma,\Tb\p_\Gamma\r_{\O_\Gamma}+\l\p_\Gamma,\Tb\p_\Gamma-\p_\Gamma\r_{\widehat{\Z}_\Gamma}-\l\w_\Gamma,\z_\Gamma-
\widetilde{\R}_\Gamma \p_\Gamma\r_{\widetilde\M_\Gamma}+\l\w_\Gamma,\w_\Gamma-
\widetilde{\R}_\Gamma \p_\Gamma\r_{\widetilde\M_\Gamma}.
\end{align*}
%where last third equality follows from the fact that 

By~\eqref{wlambdaL4}, ~\eqref{wlambdaL1}, ~\eqref{wlambdaL2}, and Young's inequality, we have
\begin{align*}
\l\w_\Gamma,\w_\Gamma\r_{\widetilde{{\bf O}}_\Gamma} &\leq \l\p_\Gamma,\Tb\p_\Gamma\r_{\O_\Gamma}+\l\p_\Gamma,\Tb\p_\Gamma-\p_\Gamma\r_{\widehat{\Z}_\Gamma}+|\l\w_\Gamma,\z_\Gamma-
\widetilde{\R}_\Gamma \p_\Gamma\r_{\widetilde\M_\Gamma}|+|\l\w_\Gamma,\w_\Gamma-
\widetilde{\R}_\Gamma \p_\Gamma\r_{\widetilde\M_\Gamma}|\\
&\leq\l\p_\Gamma,\Tb\p_\Gamma\r_{\O_\Gamma}+{C_0C_Mc_b}\|\p_\Gamma\|_{\O_\Gamma}\|\w_\Gamma\|_{\widetilde{\bf O}_\Gamma}+{C_3c_b}\|\p_\Gamma\|_{\widehat{\M}_\Gamma}\|{\bf w}_\Gamma\|_{\widetilde{\S}_\Gamma}+C_Mc_b\|\w_\Gamma\|^2_{\widetilde{{\bf O}}_\Gamma}\\
&\leq     \l\p_\Gamma,\Tb\p_\Gamma\r_{\O_\Gamma}+{(C_0C_M+C_M+C_3){\frac{c_b}{4}}}\|\p_\Gamma\|^2_{{\O}_\Gamma}+{(C_0C_M+C_M+C_3)c_b}\|{\bf w}_\Gamma\|^2_{\widetilde{{\bf O}}_\Gamma}.
\end{align*}
% When $H$ is small enough,~
{By Assumption~\ref{ulboundsassum}, we can see that} 
\begin{equation} \label{westimate1}
\begin{aligned}
\frac34\|\w_\Gamma\|^2_{\widetilde{\bf O}_\Gamma}&\leq \l\p_\Gamma,\Tb\p_\Gamma\r_{\O_\Gamma}
+\frac14\|\p_\Gamma\|^2_{{\O}_\Gamma}\\
\implies \|\w_\Gamma\|^2_{\widetilde{\bf O}_\Gamma}&\leq \frac43\bigg(
\l\p_\Gamma,\Tb\p_\Gamma\r_{\O_\Gamma}
+\frac14\|\p_\Gamma\|^2_{{\O}_\Gamma}\bigg).
%&\leq  C\frac1{\big(1-(\widetilde{C}^{(3)})^2\big)}\big(
%\l\lambdae_\Gamma,\Tb\lambdae_\Gamma\r_{\M_\Gamma}
%+C\big((\widetilde{C}^{(2)})^2+(\widetilde{C}^{(1)})^2+(\widetilde{C}^{(3)})^2\big)\|\lambdae_\Gamma\|^2_{\M_\Gamma}\big)
\end{aligned}
\end{equation}
{Thus, using \eqref{lambdawgamma}, we have}
\begin{equation*}%\label{westimate2}
\begin{aligned}
\l\p_\Gamma,\p_\Gamma\r_{\O_\Gamma}&\leq
\|\w_\Gamma\|^2_{\widetilde{{\bf O}}_\Gamma}+{2}\|\w_\Gamma-
\widetilde{\R}_\Gamma \p_\Gamma\|_{\widetilde\M_\Gamma}\|\p_\Gamma\|_{\widehat{\M}_\Gamma}+{2}|\langle\w_\Gamma,\widetilde{\R}_\Gamma{\p}_\Gamma-\w_\Gamma\rangle_{\widetilde{\Z}_\Gamma}|\\
%&\leq \|\w_\Gamma\|^2_{\widetilde{\O}_\Gamma}+
%Cc\|\p_\Gamma\|_{\M_\Gamma}(\|\w_\Gamma\|_{\widetilde{\O}_\Gamma})+Cc\|\w\|_{\widetilde{\M}_\Gamma}(\|\w\|_{\widetilde{\O}_\Gamma})\\
&\leq \|\w_\Gamma\|^2_{\widetilde{{\bf O}}_\Gamma}+
{2C_M}c_b\|\p_\Gamma\|_{\widehat{\M}_\Gamma}\|\w_\Gamma\|_{\widetilde{{\bf
    O}}_\Gamma}+{{2C_Mc_b}\|\w\|^2_{\widetilde{{\bf O}}_\Gamma}}\\
&\leq (1+{3C_M}c_b)\|\w_\Gamma\|^2_{\widetilde{{\bf
      O}}_\Gamma}+{C_M}c_b\|\p_\Gamma\|^2_{\widehat{{\bf O}}_\Gamma}\\
&\leq {(1+{3C_M}c_b)}{\frac43}\bigg(
\l\p_\Gamma,\Tb\p_\Gamma\r_{\O_\Gamma}
+\frac14\|\p_\Gamma\|^2_{\O_\Gamma}\bigg)+{C_M}c_b\|\p_\Gamma\|^2_{\widehat{{\bf
    O}}_\Gamma}\\
    &\leq 
 \frac 73
\l\p_\Gamma,\Tb\p_\Gamma\r_{\O_\Gamma}+\frac{5}6\|\p_\Gamma\|^2_{\widehat{{\bf
    O}}_\Gamma}
\end{aligned}
\end{equation*}
where %the first inequality follows from~\eqref{lambdawgamma},
the second inequality follows from~\eqref{wlambdaL3} and~\eqref{wlambdaL4}, the third inequality follows from Young's inequality and Lemma \ref{eqlambdaAu}, the fourth inequality follows from \eqref{westimate1}, and the last inequality follows from Assumption~\ref{ulboundsassum}. {Consequently,  %for sufficiently small $H$, $c_b$ becomes small enough, which yields
\begin{align*}
%\bigg(1-\frac{1+\jin{3C_M}c_b}{1-C_3c_b}{C_3}c_b-\jin{C_M}c_b\bigg)
c_l\|\p_\Gamma\|^2_{\O_\Gamma}&\leq \l\p_\Gamma,\Tb\p_\Gamma\r_{\O_\Gamma},
%\|\lambdae_\Gamma\|^2_{\M_\Gamma}&\leq C\frac{1}{(1-C^{(3)})}\|\w_\Gamma\|^2_{\M_\Gamma}.
\end{align*}
where $0<c_l<1$ is a constant independent of all parameters.}

\end{proof}

\section{Proof of Lemmas \ref{CED} and \ref{Chigamma}}\label{lemmaproof}

%==============

In this section, we will prove Lemmas \ref{CED}, \ref{Chigamma}, and the required technical lemmas.

\subsection{Proof of Lemma \ref{CED}}

{
Consider the following elliptic equation:
\begin{equation}\label{alphaellip}
\begin{cases}
-\nabla\cdot( \rho\nabla u)+r u=f, & \text{in } \Omega,\\
u=0, & \text{on } \partial\Omega,
\end{cases}
\end{equation}
where $\rho$ is defined in ~\eqref{eq:modelproblem} and $r>0$ is the
real part of $\lambda \in \CC$.
}

%We consider the elliptic extension as defined in \cite{liwidlund}.
Given ${p_\Gamma}\in W_\Gamma$, the elliptic extension $p_{E,\Gamma}
$ is defined as follows:
\begin{equation}\label{Eextension}
p_I^E=-\left(E_{II}\right)^{-1}E_{I\Gamma}{{p_\Gamma}},\quad\text{and}\quad  p_{E,\Gamma}={(p_I^E,p_\Gamma)^T},  
\end{equation}
where {$E=\begin{bmatrix}
E_{II} & E_{I\Gamma}\\
E_{\Gamma I} & E_{\Gamma \Gamma}
\end{bmatrix}$} is the {finite element matrix corresponding to} the elliptic problem
\eqref{alphaellip}.
%\cite{liwidlund}. 

Given $\p_\Gamma=(p_\Gamma,q_\Gamma)^T\in \widehat\W_\Gamma$, let ${\bf E}=\begin{bmatrix}E & {\bf 0} \\ {\bf 0} & E\end{bmatrix}$. We define the $\E$-norm for $\p_{\E,\Gamma}={(p_{E,\Gamma},q_{E,\Gamma})^T}$ as 
\begin{align}\label{normE}
\|(p_{E,\Gamma},q_{E,\Gamma})^T\|^2_{\E}:&=\begin{pmatrix}p_{E,\Gamma},q_{E,\Gamma}\end{pmatrix}{\bf E}
\begin{pmatrix}p_{E,\Gamma},q_{E,\Gamma}\end{pmatrix}^T\\
&={\|\rho^{\frac12}\nabla p_{E,\Gamma}\|^2+
r\|p_{E,\Gamma}\|^2+
\|\rho^{\frac12}\nabla q_{E,\Gamma}\|^2+
r\|q_{E,\Gamma}\|^2\notag.}
\end{align}

%\jin{Let $\widetilde\E$ be the partially assembled matrix corresponding to $\E.$
%denote $\widetilde{S}_{E,\Gamma}$ \bl{to be} the
%{corresponding} partially assembled interface Schur complement and let $\widetilde{\S}_{E,\Gamma}=\begin{pmatrix}
%E& {\bf 0}\\
%{\bf 0} &E
%\end{pmatrix}$.}
%Base on \cite{liwidlund} and under Assumption \ref{assumption_primal},
%we have the following estimate for the average operator associated with the elliptic problem in~\eqref{alphaellip}.
%\begin{equation}\label{EED}
%\|E_Dp_\Gamma\|_{\widetilde{S}_{E,\Gamma}}\leq C\left(1+\log\frac Hh\right)^2\|p_\Gamma\|_{\widetilde{S}_{E,\Gamma}}
%\end{equation}

{
Let $\widetilde{E}$ denote the partially assembled matrix
corresponding to $E$, and let $\widetilde{S}_{E,\Gamma}$
denote the associated partially assembled interface
Schur complement.
Based on~\cite{liwidlund}, under
Assumption~\ref{assumption_primal}, the following estimate
holds for the averaging operator $E_D$ associated with
the elliptic problem in~\eqref{alphaellip}:
\begin{equation}\label{EED}
\|E_D p_\Gamma\|_{\widetilde{S}_{E,\Gamma}}
\leq C\left(1+\log\frac{H}{h}\right)^2
\|p_\Gamma\|_{\widetilde{S}_{E,\Gamma}}.
\end{equation}
For any $p_\Gamma\in\widetilde W_\Gamma$, using the partially
assembled matrix $\widetilde{E}_{I\Gamma}$
associated with $E_{I\Gamma}$ ,
we define its elliptic extension
$p_{E,\Gamma}$ by
\[
p_I^E=-E_{II}^{-1}\widetilde{E}_{I\Gamma}p_\Gamma,
\qquad
p_{E,\Gamma}=
(
p_I^E,
p_\Gamma
)^T.
\] }
{
We further introduce the block diagonal matrices
\[
\widetilde{\E}
=
\begin{bmatrix}
\widetilde{E} & {\bf 0}\\
{\bf 0} & \widetilde{E}
\end{bmatrix},
\qquad
\widetilde{\S}_{\E,\Gamma}
=
\begin{bmatrix}
\widetilde{S}_{E,\Gamma} & {\bf 0}\\
{\bf 0} & \widetilde{S}_{E,\Gamma}
\end{bmatrix}.
\]
For any $\p_\Gamma=(p_\Gamma,q_\Gamma)^T
\in\widetilde{\W}_\Gamma$, let
$\p_{\E,\Gamma}=(p_{E,\Gamma},q_{E,\Gamma})^T$
denote the corresponding elliptic extension,
where $p_{E,\Gamma}$ and $q_{E,\Gamma}$ are defined
as above. We define the norm
$\|\p_{\E,\Gamma}\|_{\widetilde{\E}}$
analogously to~\eqref{normE}, with $\E$ replaced
by $\widetilde{\E}$.
By the definition of the partially assembled interface
Schur complement, we obtain
\begin{align}\label{Eequiv}
\|\p_{\E,\Gamma}\|_{\widetilde{\E}}^2
=
\|\p_\Gamma\|_{\widetilde{\S}_{\E,\Gamma}}^2.
\end{align}
}

%Based on~\cite{liwidlund}, under
%Assumption~\ref{assumption_primal}, the following estimate
%holds for the averaging operator $E_D$ associated with
%the elliptic problem in~\eqref{alphaellip}:
%\begin{equation}\label{EED}
%\|E_D p_\Gamma\|_{\widetilde{S}_{E,\Gamma}}
%\leq
%C\left(1+\log\frac{H}{h}\right)^2
%\|p_\Gamma\|_{\widetilde{S}_{E,\Gamma}}.
%\end{equation}
In the next lemma, we will establish the connection between the above elliptic extension and the  extension based on $\P$ matrix,
defined in \eqref{Pextension}.
%The relation %between the elliptic extension and
% P-extension
%by the following lemma:
\begin{lemma}\label{lemma:AE}
Given ${\p_{\Gamma}} = (p_\Gamma,q_\Gamma)^T \in \widehat{{\bf W}}_\Gamma,$ we have 
\begin{align}
\|(p_{\P,\Gamma},q_{\P,\Gamma})^T\|_{\B}&\leq  \|(p_{E,\Gamma},q_{E,\Gamma})^T\|_\E+\bigg(\sqrt{r}+\frac{|\mu|}{\sqrt r}\bigg)(\|p_{E,\Gamma}\|+\|q_{E,\Gamma}\|), \text{ and} \nonumber\\
\|(p_{E,\Gamma},q_{E,\Gamma})^T\|_{\E}&\leq C\|(p_{\P,\Gamma},q_{\P,\Gamma})^T\|_{\B}.
\end{align}
The lemma is valid for $\p_\Gamma \in \widetilde{\W}_\Gamma$ with the
$\widetilde{\E}$-norm and {$\widetilde{\B}$-norm}. The lemma holds on
the subdomains as well.
\end{lemma}
\begin{proof}
Since $(p_{E,\Gamma},q_{E,\Gamma})$ and $(p_{\P,\Gamma},q_{\P,\Gamma})$
share the same values on the subdomain boundary,
$(p_{E,\Gamma},q_{E,\Gamma})^T-(p_{\P,\Gamma},q_{\P,\Gamma})^T$ vanishes
on the subdomain boundary. We have
\begin{align*}
((p_{E,\Gamma},q_{E,\Gamma})-(p_{\P,\Gamma},q_{\P,\Gamma})){\P}(p_{\P,\Gamma},q_{\P,\Gamma})^T=0.
\end{align*}
Therefore,
\begin{align*}
\|(p_{\P,\Gamma},q_{\P,\Gamma})^T\|^2_{{\B}}&=(p_{E,\Gamma},q_{E,\Gamma}){\P}(p_{\P,\Gamma},q_{\P,\Gamma})^T\\
&=(\rho \nabla p_{\P,\Gamma},\nabla p_{E,\Gamma})+r(p_{\P,\Gamma},p_{E,\Gamma})-\mu(q_{\P,\Gamma},p_{E,\Gamma})\\
& \qquad + (\rho \nabla q_{\P,\Gamma},\nabla q_{E,\Gamma})+r(q_{\P,\Gamma},q_{E,\Gamma})+\mu(p_{\P,\Gamma},q_{E,\Gamma})\\
&\leq \|(p_{\P,\Gamma},q_{\P,\Gamma})^T\|_{{\B}}\left(\|\rho^{\frac12}\nabla p_{E,\Gamma}\|+\|\rho^{\frac12}\nabla q_{E,\Gamma}\|\right)\\
& \qquad +\|(p_{\P,\Gamma},q_{\P,\Gamma})^T\|_{{\B}}\bigg(\sqrt{r}+\frac{|\mu|}{\sqrt r}\bigg)(\|p_{E,\Gamma}\|+\|q_{E,\Gamma}\|)\\
&\leq \|(p_{\P,\Gamma},q_{\P,\Gamma})^T\|_{{\B}}\|(p_{E,\Gamma},q_{E,\Gamma})^T\|_E\\
& \qquad +\bigg(\sqrt{r}+\frac{|\mu|}{\sqrt r}\bigg)\|(p_{\P,\Gamma},q_{\P,\Gamma})^T\|_{{\B}}(\|p_{E,\Gamma}\|+\|q_{E,\Gamma}\|).
\end{align*}

{Hence, we have obtained the upper bound. For the lower bound, we have}
\begin{align*}
&\|(p_{E,\Gamma},q_{E,\Gamma})^T\|^2_{{\E}}=(p_{\P,\Gamma},q_{\P,\Gamma})\begin{pmatrix}E&{\bf 0}\\ {\bf 0} & E\end{pmatrix}(p_{E,\Gamma},q_{E,\Gamma})^T\\
&=(\rho\nabla p_{\P,\Gamma}, \nabla p_{E,\Gamma} )+r(\nabla q_{\P,\Gamma}, \nabla q_{E,\Gamma} )
\leq C\|(p_{E,\Gamma},q_{E,\Gamma})^T\|_{{\E}}\|(p_{\P,\Gamma},q_{\P,\Gamma})^T\|_{{\B}}.
\end{align*}

\end{proof}

%%%%%%%%%%%%%%%%%
%\textcolor{magenta}{The following lemma will be used, among other things, to prove Lemma \ref{upperbbound}, which shows the upper bound of the rate of convergence of the GMRES iterations.}

Now, we are ready to prove Lemma \ref{CED}.

\bf Proof of Lemma \ref{CED}:
\begin{comment}
\begin{lemma}\label{CED}
Given $\p_\Gamma=(p_\Gamma,y_\Gamma)^T\in\widetilde{\bf W}_\Gamma$, we have the following estimates for the average operator:
\begin{align}
&\|{\bf E}_{\bf D}{\bm\p}_\Gamma\|_{\widetilde\S_\Gamma}\leq CC_{ED}\|{\bf p}_\Gamma\|_{\widetilde\S_\Gamma}, \label{eq:CED1} \\
&\|{\bf E}_{\bf D}{\bm\p}_\Gamma\|_{\widetilde\O_\Gamma}\leq C \|{\bf p}_\Gamma\|_{\widetilde\O_\Gamma}+\left(1+\frac H{\sqrt\Delta t}\right)\|{\bm\pi}_\Gamma\|_{\widetilde\S_\Gamma}, \label{eq:CED2} \\
&\|{\bf E}_{\bf D}{\bm\p}_\Gamma\|_{\widetilde\O_\Gamma}\leq CC_{ED,M}\|{\bf p}_\Gamma\|_{\widetilde\O_\Gamma}, \label{eq:CED3}
\end{align}
where $C_{ED}=\bigg(1+\frac{H}{\sqrt{\Delta t}}\bigg)\bigg(1+\log \frac Hh\bigg)$, and $C_{ED,M}=\bigg(1+\frac {H}{\sqrt{\Delta t}}\bigg)^2\bigg(1+\log \frac Hh\bigg)$.
\end{lemma}
\end{comment}
\begin{proof}
 % We define $C_{ED}:=\bigg(1+\frac{H}{\sqrt\Delta t}\bigg)\bigg(1+\log \frac Hh\bigg)$.
{For \eqref{eq:CED1},} let ${\bm\xi}_\Gamma={\bf p}_\Gamma-\E_\D{\bf p}_\Gamma$. We have
\begin{align*}
\|{\bm\xi}_\Gamma\|^2_{\widetilde\S_\Gamma}&{=\|{\bm\xi}_{\P,\Gamma}\|^2_{\widetilde\P}=\|{\bm\xi}_{\P,\Gamma}\|^2_{\widetilde\B}\leq C\|{\bm\xi}_{\bf E,\Gamma}\|^2_{\widetilde{\bf E}}+C\bigg(\sqrt r+\frac{|\mu|}{\sqrt r}\bigg)^2\|{\bm\xi}_{\bf E,\Gamma}\|^2} \\
&=  C{\|{\bm\xi}_{\Gamma}\|^2_{\widetilde \S_{\E,\Gamma}}}+C\left(\sqrt{r}+\frac{|\mu|}{\sqrt r}\right)^2\left(\sum\limits_{i=1}^N\|{\bm\xi}^{(i)}_{{\bf E},\Gamma}\|^2_{\Omega_i}\right)\\
&\leq C\left(1+\min\left\{\frac{H^2}{\gamma_l}\left(\sqrt{r}+\frac{|\mu|}{\sqrt r}\right)^2,{\left(1+\frac{|\mu|}{r}\right)^2}\right\}\right)\sum\limits_{i=1}^N{\|{\bm\xi}^{(i)}_{\Gamma}\|^2_{\widetilde\S_{{\bf E},\Gamma}}}\\
&\leq {C}\left(1+\min\left\{\frac{H^2}{\gamma_l}\left(\sqrt{r}+\frac{|\mu|}{\sqrt r}\right)^2,{\bigg(1+\frac{|\mu|}{r}\bigg)^2}\right\}\right)\left(1+\log \frac Hh\right)^2{\|{\bf p}_{\Gamma}\|^2_{\widetilde\S_{\E,\Gamma}}}\\
&= {C}\left(1+\min\left\{\frac{H^2}{\gamma_l}\left(\sqrt{r}+\frac{|\mu|}{\sqrt r}\right)^2,{\bigg(1+\frac{|\mu|}{r}\bigg)^2}\right\}\right)\left(1+\log \frac Hh\right)^2\|{\bf p}_{\E,\Gamma}\|^2_{\widetilde{\E}}\\
&\leq  CC^2_{ED}\|{\bf p}_{\P,\Gamma}\|^2_{\widetilde{\B}}= CC_{ED}^2\|{\bf p}_\Gamma\|^2_{\widetilde\S_\Gamma},
\end{align*}
where $C^2_{ED}$ is defined in \EQ{constants}.
%{$C^2_{ED}=(1+\min\{\frac{H^2}{\gamma_l}(\sqrt{r}+\frac{|\mu|}{\sqrt
%r})^2,{(1+\frac{|\mu|}{r})^2}\})(1+\log \frac Hh)^2$.
The first equality follows from
Lemma~\ref{eqlambdaAu}, while the first inequality
follows from Lemma~\LA{AE}. The second inequality
is obtained by applying the Poincar\'e inequality
and the definitions of the $\widetilde{\E}$-norm
and the $\widetilde{\S}_{\E,\Gamma}$-norm.
The third equality follows from~\eqref{Eequiv},
and the third inequality follows from
the averaging operator estimate~\eqref{EED}
for the elliptic problem.
Finally, the last inequality follows from
Lemma~\ref{lemma:AE}.%\cite[Lemma 2.7]{TuThesis}. 

This implies
\[
\|\E_\D{\p}_\Gamma\|_{\widetilde\S_\Gamma}\leq C \|\p_\Gamma\|_{\widetilde\S_\Gamma}+C  \|{\bm\xi}_\Gamma\|_{\widetilde\S_\Gamma}\leq {C}C_{ED}\|\p_\Gamma\|_{\widetilde\S_\Gamma},
\]
{which is our desired result.

  For \eqref{eq:CED3}, we have}
\begin{align}\label{eq:CED2}
\|{\bm\xi}_\Gamma\|_{\widetilde{\bf O}_\Gamma}&\leq C\|{\bm\xi}_\Gamma\|_{\widetilde\S_\Gamma}+C{{\sqrt{{|\mu|}}}}\|{\bm\xi}_{\P,\Gamma}\|=C\|{\bm\xi}_\Gamma\|_{\widetilde\S_\Gamma}+C\sqrt{|\mu|}\sum\limits_{i=1}^N(\|{\bm\xi}^{(i)}_{\P,\Gamma}\|^2_{\Omega_i})^{\frac12}\nonumber\\
&\leq C\|{\bm\xi}_\Gamma\|_{\widetilde\S_\Gamma}+{C}\min\left\{\sqrt{|\mu|}\frac{H}{\sqrt{\gamma_l}},\frac{\sqrt{|\mu|}}{\sqrt{r}}\right\}\left(\sum\limits_{i=1}^N\|{\bm\xi}^{(i)}_{\Gamma}\|^2_{\S^{(i)}_\Gamma}\right)^{\frac12}\nonumber\\
&=C\left(1+\min\left\{\sqrt{|\mu|}\frac{H}{\sqrt{\gamma_l}},\frac{\sqrt{|\mu|}}{\sqrt{r}}\right\}\right)\|{\bm\xi}_\Gamma\|_{\widetilde\S_\Gamma},
%\\
%&\leq \left(1+\frac H{\sqrt\Delta t}\right)\|{\bm\xi}_\Gamma\|_{\widetilde\S_\Gamma}.
\end{align}
where the first inequality follows from~Lemma~\ref{eqlambdaAu}, \eqref{normMtilde}, and~\eqref{lambdauMwilde}, while the second inequality
follows from the Poincar\'e inequality
and the definitions of the $\widetilde{\P}$-norm
and the $\widetilde{\S}_{\Gamma}$-norm.

\begin{comment}
Therefore,
\begin{align*}
\|\E_\D{\x}_\Gamma\|_{{\widetilde{\bf O}_\Gamma}}\leq \|{\bf x}_\Gamma\|_{\widetilde{\bf O}_\Gamma}+\|{\bm\xi}_\Gamma\|_{\widetilde{\bf O}_\Gamma}\leq C \|{\bf x}_\Gamma\|_{\widetilde{\bf O}_\Gamma}+\left(1+\min\left\{\sqrt{|\mu|}\frac{H}{\sqrt{\gamma}},\frac{\sqrt{|\mu|}}{\sqrt{r}}\right\}\right)\|{\bm\xi}_\Gamma\|_{\widetilde\S_\Gamma}.
\end{align*}
{Finally, for \eqref{eq:CED3}, we have}
\end{comment}
{Therefore, }
\begin{align*}
\|{\bm\xi}_\Gamma\|_{\widetilde{\bf O}_\Gamma}
&\leq  C\left(1+\min\left\{\sqrt{|\mu|}\frac{H}{\sqrt{\gamma_l}},\frac{\sqrt{|\mu|}}{\sqrt{r}}\right\}\right)\|{\bm\xi}_\Gamma\|_{\widetilde\S_\Gamma}\\
&\leq {C\left(1+\min\left\{\sqrt{|\mu|}\frac{H}{\sqrt{\gamma_l}},\frac{\sqrt{|\mu|}}{\sqrt{r}}\right\}\right)C_{ED}\|{\p}_\Gamma\|_{\widetilde\S_\Gamma}} \\
&{\leq C\left(1+\min\left\{\sqrt{|\mu|}\frac{H}{\sqrt{\gamma_l}},\frac{\sqrt{|\mu|}}{\sqrt{r}}\right\}\right)C_{ED}\|{\bf p}_\Gamma\|_{{\widetilde {\bf O}_\Gamma}}}\\
%& = C\left(1+\min\left\{\sqrt{|\mu|}\frac{H}{\sqrt{\gamma}},\frac{\sqrt{|\mu|}}{\sqrt{r}}\right\}\right)\left(1+\log \frac Hh\right)\|{\bf p}_\Gamma\|_{{\widetilde {\bf O}_\Gamma}} \\
%& = \color{blue}{C\left(1+\min\left\{\sqrt{|\mu|}\frac{H}{\sqrt{\gamma}},\frac{\sqrt{|\mu|}}{\sqrt{r}}\right\}\right)C_{ED}\|{\bf p}_\Gamma\|_{{\widetilde {\bf O}_\Gamma}} }\\
& {= CC_{ED,M}\|\p_\Gamma\|_{\widetilde {\bf O}_\Gamma},}
\end{align*}
{where $C_{ED,M}$ is defined in \EQ{constants}. The first inequality follows from \eqref{eq:CED2}, the second inequality follows from \eqref{eq:CED1}, and the third inequality follows from Lemma \ref{eqlambdaAu}.}
\end{proof}

\subsection{Proof of Lemma \ref{Chigamma}}
\begin{comment}
\textcolor{magenta}{In this section, we want to show the following result for the convergence rate of the GMRES iterations.}
\begin{lemma}(Upper and lower bound)\label{1bigresultlemma}
    Given $\x_\Gamma \in \textcolor{magenta}{\widehat \O_\Gamma}$, when $H$ is sufficiently small, we have
    \begin{align*}
        \langle{\bf T}\x_\Gamma,{\bf T}{\x}_\Gamma\rangle_{{\O}_\Gamma} &\leq C^2_u\l\x_\Gamma,\x_\Gamma\r_{\O_\Gamma}, \textcolor{magenta}{\text{ and }}\\%\label{ZL22tilde},
        c_{l}\langle\x_\Gamma,\x_\Gamma\rangle_{\O_\Gamma} &\leq  \l\x_\Gamma,{\bf T}\x_\Gamma\r_{\O_\Gamma}.
    \end{align*}
    \textcolor{magenta}{Here, $C_M,$ $C_Z,$ and $C$ are positive constants independent of $H,$ $h,$ and $\beta$; and $C$, $C_3$ are constants independent of $H,h,\Delta t,r,\mu$ and $\alpha$. The constants $c$, $C_u,$ and $c_l$ are defined in Lemmas \ref{Chigamma}, \ref{upperbbound}, and \ref{cl}.}    
\end{lemma}
\end{comment}

\normalfont{We first show the following estimates for the asymmetric bilinear forms $\langle \cdot, \cdot \rangle_{\widehat \Z_\Gamma}$ and $\langle \cdot, \cdot \rangle_{\widetilde{\Z}_\Gamma}$.}

\begin{lemma}\label{lowerZ}
Given ${\bf p}_\Gamma=(p_\Gamma,q_\Gamma)^T,{\bf u}_\Gamma=(u_\Gamma,v_\Gamma)^T\in\widehat{\W}_\Gamma$, we have 
\begin{align}
%&\langle{\bf p}_\Gamma,{\bf u}_\Gamma\rangle_{\widehat\S_\Gamma}\leq C\bigg(1+\frac{|\mu|}{{r}}\bigg)\|{\bf p}_\Gamma\|_{\widehat\S_\Gamma}\|{\bf u}_{\Gamma}\|_{\widehat\S_\Gamma},\label{s1}\\
%&\langle{\bf p}_\Gamma,{\bf u}_\Gamma\rangle_{\Z_\Gamma}\leq C\bigg(\frac{|\mu|}{{\Delta t}}\bigg)\|{\bf p}_{\P,\Gamma}\|_{\T_h}\|{\bf u}_{\P,\Gamma}\|_{\T_h}\label{z2}\\
&\langle{\bf p}_\Gamma,{\bf u}_\Gamma\rangle_{\widehat{\Z}_\Gamma}\leq \sqrt{|\mu|}\|{\bf p}_\Gamma\|_{\O_\Gamma}\|{{{\bf u}_{\P,\Gamma}}}\|.\label{z3}
\end{align}
The same results hold for ${\bf p}_\Gamma,{\bf
  u}_\Gamma\in\widetilde{\W}_\Gamma$ with the corresponding norms. 
\end{lemma}
\begin{proof} Let $\p_{\Gamma}, \u_{\Gamma} \in \widehat
  \W_{\Gamma}$. 
  \begin{comment}
  For \eqref{s1}, by Lemma \ref{eqlambdaAu},
  we have 
    \begin{equation*}
        \langle{\bf p}_\Gamma,{\bf u}_\Gamma\rangle_{\widehat \S_\Gamma} = \langle\p_{\P,\Gamma},\u_{\P, \Gamma}\rangle_{\P}.
    \end{equation*}
Therefore, 
\begin{align*}
\langle{\bf p}_\Gamma,{\bf u}_\Gamma\rangle_{\widehat \S_\Gamma}&=(\rho\nabla p_{\P,\Gamma},\nabla u_{\P,\Gamma})+r(p_{\P,\Gamma},u_{\P,\Gamma})-\mu(q_{\P,\Gamma},u_{\P,\Gamma})\\
&\qquad+ (\rho\nabla q_{\P,\Gamma},\nabla v_{\P,\Gamma})+r(q_{\P,\Gamma},v_{\P,\Gamma})+\mu(p_{\P,\Gamma},v_{\P,\Gamma})\\
&\leq C\left(1+\frac{|\mu|}{r}\right)\left(\|{\rho}^{\frac12}\nabla p_{\P,\Gamma}\|+r\|p_{\P,\Gamma}\|+ \|{\rho}^{\frac12}\nabla y_{\P,\Gamma}\|+r\|q_{\P,\Gamma}\|\right)\\
&\qquad \times \left(\|{\rho}^{\frac12}\nabla u_{\P,\Gamma}\|+r\|u_{\P,\Gamma}\|+\|{\rho}^{\frac12}\nabla v_{\P,\Gamma}\|+r\|v_{\P,\Gamma}\|\right)\\
&\leq C\left(1+\frac{|\mu|}{r}\right)\|\p_\Gamma\|_{\widehat\S_\Gamma}\|\u_\Gamma\|_{\widehat\S_\Gamma}.
\end{align*}
\end{comment}
%{For \eqref{z3}, we have}
{We have}
\begin{align*}
\langle{\bf p}_\Gamma,{\bf u}_\Gamma\rangle_{\widehat{\Z}_\Gamma}&=-\mu(q_{\P,\Gamma},u_{\P,\Gamma})+\mu(p_{\P,\Gamma},v_{\P,\Gamma})\\
&\leq |\mu|\|q_{\P,\Gamma}\|\|u_{\P,\Gamma}\|+|\mu|\|p_{\P,\Gamma}\|\|v_{\P,\Gamma}\|
\leq \sqrt{|\mu|}\|{\bf p}_\Gamma\|_{\O_\Gamma}\|\u_{\P,\Gamma}\|.
\end{align*}
\end{proof}

{Now,} given $(f,g)\in L^2(\Omega)\times L^2(\Omega)$, let $\varphi^*_f$ and $\varphi^*_g$ denote the solutions to the {dual problem}~\eqref{dualeq} corresponding to right-hand side functions $f$ and $g$, respectively.
Define $\varphi_\f=(\varphi_f,\varphi_g)^T, \widetilde\varphi_\f=(\widetilde\varphi_f,\widetilde\varphi_g)^T$ as the solutions to the following equations
\begin{align}
a(\p;\varphi_\f)&=({p},f)+({q},g), \text{ for all } \p=(p,q)^T \in {\W},\label{afg1}\\
\widetilde{a}(\p;\widetilde\varphi_\f)&=({p},f)+({q},g), \text{ for all } \p=(p,q)^T \in \widetilde{\W}, \label{afg2}
\end{align}
{where the bilinear forms $a(\cdot,\cdot)$ and $\widetilde{a}(\cdot,\cdot)$ are defined in ~\eqref{adef} and ~\eqref{atildedef}.}
{We have the following lemmas.}
\begin{lemma}\label{lemma:dualmain}
{Under Assumptions \ref{assumption_primal}, \ref{H2regularity},} given $\p=(p,q)^T\in\widetilde{\W},$ we have 
\begin{align*}
|\widetilde{a}(\p;\varphi_\f)-(p,f)-(q,g)|\leq C{\frac {H\sqrt{\gamma_u}}{\gamma_l}}\|\p\|_{{\widetilde\B}}(\|f\|+\|g\|).
\end{align*}
\end{lemma}
\begin{proof}
  We have
\begin{align*}
&\left |\widetilde{a}(\p;\varphi_\f)-(p,f)-(q,g)\right| =|\widetilde{a}((p,q)^T;(\varphi_f,\varphi_g)^T)-(p,f)-(q,g)|\\
&=|\widetilde{a}((p,q)^T;(\varphi^*_f,\varphi^*_g)^T)-(p,f)-(q,g)|\\
&={\Biggl\lvert}\sum\limits_{i=1}^N(\rho\nabla p,\nabla \varphi^*_f)_{\Omega_i}+r(p,\varphi^*_f)_{\Omega_i} -\mu(q,\varphi^*_f)_{\Omega_i}+ (\rho\nabla q,\nabla \varphi^*_g)_{\Omega_i} \\
&\qquad +r(q,\varphi^*_g)_{\Omega_i} +\mu(p,\varphi^*_g)_{\Omega_i}-(p,f)_{\Omega_i}-(q,g)_{\Omega_i}{\Biggr\rvert}\\
&={\Biggl\lvert}\sum\limits_{i=1}^N\bigg((p,-\nabla\cdot (\rho\nabla \varphi^*_f)+r\varphi^*_f+\mu\varphi^*_g-f)_{\Omega_i}+\l p,\rho\nabla\varphi^*_f\cdot{\bf n}\r_{\partial\Omega_i}\\
&\qquad+(q,-\nabla\cdot (\rho\nabla \varphi^*_g)+r\varphi^*_g-\mu\varphi^*_f-g)_{\Omega_i}+\l q,\rho\nabla\varphi^*_g\cdot{\bf n}\r_{\partial\Omega_i}\bigg){\Biggr\rvert}\\
&={\Biggl\lvert}\sum\limits_{i=1}^N \l p,\rho\nabla\varphi^*_f\cdot{\bf n}\r_{\partial\Omega_i}+\l q, \rho\nabla\varphi^*_g\cdot{\bf n}\r_{\partial\Omega_i}{\Biggr\rvert},
\end{align*}
where the {second equality} follows from the Galerkin orthogonality
for the dual problem.

Under Assumption \ref{assumption_primal}, we have %\textcolor{magenta}{Continuing, we have}
\begin{align*}
&{\Biggl\lvert}\sum\limits_{i=1}^N \l p, \rho\nabla\varphi^*_f\cdot{\bf
                 n}\r_{\partial\Omega_i}+\l q, \rho\nabla\varphi^*_g\cdot{\bf n}\r_{\partial\Omega_i}{\Biggl\rvert}\\
&={\Biggl\lvert}\sum\limits_{i=1}^N\sum\limits_{\mathcal{F}\subset\partial\Omega_{ij}}\l  p-\overline{p}_{\mathcal{F}}, \rho\nabla\varphi^*_f\cdot{\bf n}\r_{\mathcal{F}}+\l q-\overline{q}_{\mathcal{F}}, \rho\nabla\varphi^*_g\cdot{\bf n}\r_{\mathcal{F}}{\Biggl\rvert}\\
&={\Biggl\lvert}\sum\limits_{i=1}^N\sum\limits_{\mathcal{F}\subset\partial\Omega_{ij}}\l   p-\overline{p}_{\mathcal{F}}, \rho\nabla(\varphi^*_f-I_H\varphi^*_f)\cdot{\bf n}\r_{\mathcal{F}}+\l q-\overline{q}^*_{\mathcal{F}}, \rho\nabla(\varphi^*_g-I_H\varphi^*_g)\cdot{\bf n}\r_{\mathcal{F}}{\Biggl\rvert}\\
% &\leq CH|p|_{H^1}|\varphi^*_f|_{H^2}+CH|q|_{H^1}|\varphi^*_g|_{H^2}
    &\leq  C{H\sqrt\gamma_u(|\rho^{\frac12}p|_{H^1}+|\rho^{\frac12}q|_{H^1})}(|\varphi^*_f|_{H^2}+|\varphi^*_g|_{H^2})    \leq C{{H}\sqrt\gamma_u\|(p,q)\|_{{\widetilde\B}}(|\varphi^*_f|_{H^2}+|\varphi^*_g|_{H^2})}\\
&\leq  C{\frac{H\sqrt{\gamma_u}}{\gamma_l}\|(p,q)\|_{{\widetilde\B}}(\|f\|+\|g\|)=C\frac {H\sqrt\gamma_u}{\gamma_l}\|\p\|_{{\widetilde\B}}(\|f\|+\|g\|)},
\end{align*}
{where the first inequality follows from~\cite[(7.47)]{TZAD2021}, the trace inequality and the  Poincaré inequality. The last inequality follows from~Assumption~\ref{H2regularity}.}
%\textcolor{magenta}{Here, $\mathcal{F}$ represents the faces of the subdomains of $\Omega$.}
\end{proof}

\begin{lemma}\label{varphifgH}
    {Let $(f,g) \in L^2(\Omega) \times L^2(\Omega)$ and {$(\varphi_f, \varphi_g)^T$}, ${(\widetilde \varphi_{f}, \widetilde \varphi_g)^T}$ be solutions of \eqref{afg1} and \eqref{afg2}. Then}
    \begin{align*}
        \|(\varphi_f-\widetilde\varphi_f,\varphi_g-\widetilde\varphi_g)^T\|_{\widetilde{\B}}
        +\sqrt{|\mu|}(\|\varphi_f-\widetilde\varphi_f\|+\|\varphi_g-\widetilde\varphi_g\|)&\leq C {\frac {H\sqrt{\gamma_u}}{\gamma_l}}(\|f\|+\|g\|).
    \end{align*}
\end{lemma}

\begin{proof}
 {Without loss of generality, we assume that $\mu>0$.
Then, by~\eqref{ap}, we obtain}
\begin{align}\label{dual1}
&\|(\varphi_f-\widetilde\varphi_f,\varphi_g-\widetilde\varphi_g)^T\|^2_{\bf
                             \Btilde}+\mu(\|\varphi_f-\widetilde\varphi_f\|^2+\|\varphi_g-\widetilde\varphi_g\|^2)\nonumber\\
&=\widetilde{a}\big((\varphi_f-\widetilde\varphi_f+\varphi_g-\widetilde\varphi_g,\varphi_g-\widetilde\varphi_g-(\varphi_f-\widetilde\varphi_f))^T;(\varphi_f-\widetilde\varphi_f,\varphi_g-\widetilde\varphi_g)^T\big)\nonumber\\
&=\widetilde{a}\big((\varphi_f-\widetilde\varphi_f+\varphi_g-\widetilde\varphi_g,\varphi_g-\widetilde\varphi_g-(\varphi_f-\widetilde\varphi_f))^T;(\varphi_f,\varphi_g)^T\big) \nonumber\\
&\qquad-\widetilde{a}\big((\varphi_f-\widetilde\varphi_f+\varphi_g-\widetilde\varphi_g,\varphi_g-\widetilde\varphi_g-(\varphi_f-\widetilde\varphi_f))^T;(\widetilde\varphi_f,\widetilde\varphi_g)^T\big) \nonumber\\
&=\widetilde{a}\big((\varphi_f-\widetilde\varphi_f+\varphi_g-\widetilde\varphi_g,\varphi_g-\widetilde\varphi_g-(\varphi_f-\widetilde\varphi_f))^T;(\varphi_f,\varphi_g)^T\big) \nonumber\\
&\qquad-\big(\varphi_f-\widetilde\varphi_f+\varphi_g-\widetilde\varphi_g,f\big)-\big(\varphi_g-\widetilde\varphi_g-(\varphi_f-\widetilde\varphi_f),g\big)\nonumber\\
&\leq C{\frac {H\sqrt \gamma_u}{\gamma_l}}\|\big(\varphi_f-\widetilde\varphi_f+\varphi_g-\widetilde\varphi_g,\varphi_g-\widetilde\varphi_g-(\varphi_f-\widetilde\varphi_f)\big)^T\|_{{\widetilde{\B}}}(\|f\|+\|g\|),
%%&\leq  CH(\Delta t)^{-\frac12}(\|(\varphi_f-\widetilde\varphi_f,\varphi_g-\widetilde\varphi_g)\|_P+\|(\varphi_g-\widetilde\varphi_g,-(\varphi_f-\widetilde\varphi_f))\|_P)(\|f\|+\|g\|)\\
%&\leq CH\|\big(\varphi_f-\widetilde\varphi_f,\varphi_g-\widetilde\varphi_g\big)\|_{{\P}}(\|f\|+\|g\|),
\end{align}
where we use {~\eqref{afg2} for the last equality  and Lemma \LA{dualmain} for the last inequality.}

% where the last inequality uses \eqref{dual1}.

Moreover,   we have the following estimate
  \begin{align}\label{dual2}
&\|(\varphi_f-\widetilde\varphi_f+\varphi_g-\widetilde\varphi_g,\varphi_g-\widetilde\varphi_g-(\varphi_f-\widetilde\varphi_f))^T\|{^2_{\widetilde{\B}}}
=\|(\varphi_f-\widetilde\varphi_f,\varphi_g-\widetilde\varphi_g)+(\varphi_g-\widetilde\varphi_g,-(\varphi_f-\widetilde\varphi_f))^T\|{^2_{\widetilde{\B}}}\nonumber\\
=&\bigg((\varphi_f-\widetilde\varphi_f,\varphi_g-\widetilde\varphi_g)+(\varphi_g-\widetilde\varphi_g,-(\varphi_f-\widetilde\varphi_f))\bigg){\widetilde{\P}}\bigg((\varphi_f-\widetilde\varphi_f,\varphi_g-\widetilde\varphi_g)^T+(\varphi_g-\widetilde\varphi_g,-(\varphi_f-\widetilde\varphi_f))^T\bigg)\nonumber\\
\textcolor{cyan}{=} &2\|(\varphi_f-\widetilde\varphi_f,\varphi_g-\widetilde\varphi_g)^T\|{^2_{\widetilde{\B}}}+(\varphi_g-\widetilde\varphi_g,-(\varphi_f-\widetilde\varphi_f)){\widetilde{\P}}(\varphi_f-\widetilde\varphi_f,\varphi_g-\widetilde\varphi_g)^T\nonumber\\
&\qquad +((\varphi_f-\widetilde\varphi_f),\varphi_g-\widetilde\varphi_g){\widetilde{\P}}(\varphi_g-\widetilde\varphi_g,-(\varphi_f-\widetilde\varphi_f))^T =2 \|(\varphi_f-\widetilde\varphi_f,\varphi_g-\widetilde\varphi_g)^T\|{^2_{\widetilde{\B}}},
  \end{align}
 where we use \eqref{munorm} in Lemma \ref{lem:normp} for the last equality.

  Plugging \eqref{dual2} in \eqref{dual1}~{and applying Young's inequality}, we have
  \begin{align*}
&\|(\varphi_f-\widetilde\varphi_f,\varphi_g-\widetilde\varphi_g)^T\|^2_{\bf
                               \Btilde}+\mu(\|\varphi_f-\widetilde\varphi_f\|^2+\|\varphi_g-\widetilde\varphi_g\|^2)\nonumber\\
    &\leq
      C{\frac {H\sqrt \gamma_u}{\gamma_l}}\|\big(\varphi_f-\widetilde\varphi_f+\varphi_g-\widetilde\varphi_g,\varphi_g-\widetilde\varphi_g-(\varphi_f-\widetilde\varphi_f)\big)^T\|_{{\widetilde{\B}}}(\|f\|+\|g\|)\\
    &\leq C{\frac {H\sqrt \gamma_u}{\gamma_l}}\|\big(\varphi_f-\widetilde\varphi_f,\varphi_g-\widetilde\varphi_g\big)^T\|_{{\widetilde{\B}}}(\|f\|+\|g\|).
  \end{align*}

\end{proof}

%%%

Given $\p_\Gamma\in\widehat{\W}_\Gamma$, recall that
$\w_\Gamma=\widetilde{\S}^{-1}_\Gamma\widetilde{\R}_{\D,\Gamma}\widehat{\S}_\Gamma\p_\Gamma$, {as}
defined in \eqref{wzdef}.
 Using a similar proof as~\cite[Lemma 7.11]{TuLi:2008:BDDCAD}, we can obtain the following two lemmas.
% Recall $\widetilde{\R}_\Gamma$ is the injection vector from $\widethat{\Lambdae}_\Gamma$ into $\widetilde{\Lambdae}_\Gamma$, 
\begin{lemma}\label{Bwx0}
For any $\u\in\widetilde{\R}(\W)$,
$$\widetilde{a}\big(\w_{\P,\Gamma}-\widetilde{\R}(\p_{\P,\Gamma});\u\big)=0.$$
\end{lemma}
%%%%%
\begin{lemma}\label{wxerror}
%Let $\w_\Gamma=\widetilde{\S}^{-1}_\Gamma\widetilde{\bf R}_{\bf D,\Gamma}\widehat\S_\Gamma\x_\Gamma$. Then we have
$${{\|{\bf w}_{\P,\Gamma}-\p_{\P,\Gamma}\|}}\leq
C_M{\frac H{\sqrt \gamma_l}}\|\w_{\P,\Gamma}\|_{\widetilde{\bf O}},$$
where {$C_M=C\frac{\sqrt{\gamma_u}}{\sqrt\gamma_l}$, {defined
    in \EQ{constants}},  and $C$ is a positive constant independent of parameters.}
\end{lemma}

\begin{proof}
Denote {$\w_{\P,\Gamma}:=(w_{\P,\Gamma},r_{\P,\Gamma})^T$~and $\p_{\P,\Gamma}:=(p_{\P,\Gamma},q_{\P,\Gamma})^T$}. Since
\begin{align*}
{{\|{\bf w}_{\P,\Gamma}-\p_{\P,\Gamma}\|}}=\sup\limits_{(f,g)\in {L^2(\Omega)}}\frac{(w_{\P,\Gamma}-p_{\P,\Gamma},f)+(r_{\P,\Gamma}-q_{\P,\Gamma},g)}{(\|f\|^2+\|g\|^2)^{\frac12}},
\end{align*}
we will consider an estimate of $(w_{\P,\Gamma}-p_{\P,\Gamma},f)+(r_{\P,\Gamma}-q_{\P,\Gamma},g)$. {We have} 
\begin{align*}
&|(w_{\P,\Gamma}-p_{\P,\Gamma},f)+(r_{\P,\Gamma}-q_{\P,\Gamma},g)|=|\widetilde{a}({\bf w}_{\P,\Gamma};\widetilde\varphi_{\f})-a({\p}_{\P,\Gamma};\varphi_{\f})|\\
&=|\widetilde{a}({\bf w}_{\P,\Gamma};\widetilde\varphi_{\f})-\widetilde{a}(\widetilde{\bf R}{\bf p}_{\P,\Gamma};\widetilde{\bf R}\varphi_{\f})| =|\widetilde{a}({\bf w}_{\P,\Gamma};\widetilde\varphi_{\f})-\widetilde{a}({\bf w}_{\P,\Gamma};\widetilde{\bf R}\varphi_{\f})|=
|\widetilde{a}({\bf w}_{\P,\Gamma};\widetilde\varphi_{\f}-\varphi_{\f})|\\
&\leq {|}(\rho\nabla w_{\P,\Gamma},\nabla(\widetilde\varphi_f-\varphi_f))+r(w_{\P,\Gamma},(\widetilde\varphi_f-\varphi_f))-\mu(r_{\P,\Gamma},\widetilde\varphi_f-\varphi_f){|}\\
&\qquad+ {|}(\rho\nabla r_{\P,\Gamma},\nabla(\widetilde\varphi_g-\varphi_g))+r(r_{\P,\Gamma},(\widetilde\varphi_g-\varphi_g))+\mu(w_{\P,\Gamma},(\widetilde\varphi_g-\varphi_g)){|}:=I+II,
\end{align*}
where the first equality follows from~\eqref{afg1} and~\eqref{afg2}, {and} the third equality follows from~Lemma~\ref{Bwx0}. By Lemma~\ref{varphifgH}, we have
\begin{align*}
I&=|(\rho\nabla w_{\P,\Gamma},\nabla(\widetilde\varphi_f-\varphi_f))+r(w_{\P,\Gamma},(\widetilde\varphi_f-\varphi_f))-\mu(r_{\P,\Gamma},\widetilde\varphi_f-\varphi_f)|\\
&\leq \|\w_{\P,\Gamma}\|_{\widetilde{\B}}\|(\varphi_f-\widetilde\varphi_f,\varphi_g-\widetilde\varphi_g)\|_{\widetilde{\B}}+\|\w_{\P,\Gamma}\|_{\widetilde{\bf O}}\sqrt{\mue}
\|\varphi_f-\widetilde\varphi_f\|\\
&\leq{C\frac {H\sqrt \gamma_u}{\gamma_l}\|\w_{\P,\Gamma}\|_{\widetilde{\bf O}}(\|f\|+\|g\|)=C_M\frac {H}{\sqrt \gamma_l}\|\w_{\P,\Gamma}\|_{\widetilde{\bf O}}(\|f\|+\|g\|),}
%\leq C H(\Delta t)^{-\frac12}(1+\frac{\mu}{r})\|\w_{\P,\Gamma}\|_\P(\|f\|_\Omega+\|g\|_\Omega). 
\end{align*}
where {$C_M:=C\frac{\sqrt{\gamma_u}}{\sqrt\gamma_l}$}. {Estimating $II$ in a similar way, we will arrive at the result.}
%\begin{align*}
%\|{\bf w}_{P,\Gamma}-\x_{P,\Gamma}\|_{\T_h}\leq C H(\Delta t)^{-\frac12}(1+\frac{\mu}{r})\|\w_{\P,\Gamma}\|_\P\leq CC_{ED} H(\Delta t)^{-\frac12}(1+\frac{\mu}{r})^2\|\x_{\Gamma}\|_{\widetilde{\S}_\Gamma}.
%\end{align*}
\end{proof}

\begin{lemma}\label{HTxdiffererence}
Given $\p_\Gamma\in\widehat\W_\Gamma,$ we have the following estimate:
\begin{align*}
\|\mathcal{H}_{\P}({\bf T}\p_\Gamma-\p_\Gamma)\|\leq
 { C_0C_M\frac H{\sqrt\gamma_l}}C_{ED}\|\w_\Gamma\|_{\widetilde{{\bf O}}_\Gamma}.
\end{align*}
Here, $\H_\P (\p_\Gamma)=\p_{\P,\Gamma}$ denotes the $\P$-extension of $\p_\Gamma$,
defined in \eqref{Pextension}. {$C_M$ is defined in
  \EQ{constants}, %Lemma~\ref{wxerror},
  and $C_0>1$ is a constant independent of parameters. }
\begin{proof}
Let $\widehat{\R}_{\Gamma}^{(i)}, \overline{\R}_{\Gamma}^{(i)} $ be the restriction operators 
from ${\W}_\Gamma$, $\widetilde{\W}_\Gamma$ to $\W^{(i)}_\Gamma$, respectively. By a similar argument as in the proof of~\cite[Lemma 6.10]{TZAD2021}, we have
\begin{align*}
&\|\mathcal{H}_{\P}({\bf T}\p_\Gamma-\p_\Gamma)\|=\left(\sum\limits_{i=1}^N\|\mathcal{H}^{(i)}_{\P}({\bf T}\p^{(i)}_\Gamma-\p^{(i)}_\Gamma)\|^2_{\Omega_i}\right)^{\frac12}\\
&\leq \left( \sum_{i=1}^{N} 
\big\| \mathcal{H}_{\P} \left( \widehat{\R}_{\Gamma}^{(i)} \widetilde{\R}_{\D,\Gamma}^{T} \w_{\Gamma} - \overline{\R}_{\Gamma}^{(i)} \w_{\Gamma} \right) \big\|^2_{\Omega_i}\right)^{\frac12} 
+ \left( \sum_{i=1}^{N} \| \mathcal{H}_{\P} \left( \overline{\R}_{\Gamma}^{(i)} \w_{\Gamma} - \widehat{\R}_{\Gamma}^{(i)} \p_{\Gamma} \right)\|^2_{\Omega_i} 
\right)^{\frac12}\\
&:=I+II.
\end{align*}
For the estimate of $I$, we have
\begin{align*}
I&\leq {C}H\left(\sum\limits_{i=1}^N | \mathcal{H}_{\P} \big( \overline{\R}_{\Gamma}^{(i)} \w_{\Gamma} - \widehat{\R}_{\Gamma}^{(i)}\w_\Gamma)|^2_{H^1(\Omega_i)} \right)^{\frac12}
\leq {C{\frac{H}{\sqrt\gamma_l}}}\|{\E}_{\D,\Gamma}\w_\Gamma-\w_\Gamma\|_{\widetilde\S_\Gamma}\leq  C {{\frac{H}{\sqrt\gamma_l}}}C_{ED}\|\w_\Gamma\|_{\widetilde\S_\Gamma},
%&\leq CH(\Delta t)^{-\frac12}C^2_{ED}(1+\frac{|\mu|}{r})\|\x_\Gamma\|_{\widehat{\S}_\Gamma}
\end{align*}
where the last inequality follows from~Lemma~\ref{CED}. For the estimate of $II$, by Lemma~\ref{wxerror}, we have 
\begin{align*}
II \leq \|\mathcal{H}_{\P}(\w_{\Gamma}-\p_{\Gamma})\|\leq
  {C_M\frac{H}{\sqrt \gamma_l}}\|\w_{\P,\Gamma}\|_{\widetilde{\bf O}}{=C_M\frac{H}{\sqrt\gamma_l}\|\w_{\Gamma}\|_{\widetilde{\bf O}_\Gamma}}.
\end{align*}
Therefore, we have 
\[
\|\mathcal{H}_{\P}({\bf T}\p_\Gamma-\p_\Gamma)\|\leq C_Z{\frac H{\sqrt\gamma_l}}C_{ED}\|\w_\Gamma\|_{\widetilde\O_\Gamma},
\]
where $C_Z=C_M+C.${~To conclude the proof, we denote the constant $C$ in $C_M$ as $C_1$; i.e., $C_M=C_1\frac{\sqrt{\gamma_u}}{\sqrt{\gamma_l}}$. Similarly, we denote the constant $C$ in $C_Z$ as $C_2$; i.e., $C_Z=C_M+C_2$. Then, since $\gamma_l\leq \gamma_u$, we have 
\[
C_Z=C_M+C_1\left(\frac{C_2}{C_1}\right)\leq 
C_M+C_1\frac{\sqrt{\gamma_u}}{\sqrt{\gamma_l}}\left(\frac{C_2}{C_1}\right)= \left(1+\frac{C_2}{C_1}\right)C_M\leq C_0C_M,
\]
where $C_0>1$ is a constant independent of all parameters.
}

\end{proof}
\end{lemma}
%%%%%%%%%%%
%\textcolor{magenta}{Now, we can prove some important estimates that
%will be particularly relevant in Lemmas \ref{upperbbound} and
%\ref{cl}.}
We are now ready to prove Lemma \ref{Chigamma}.

{\bf Proof of Lemma \ref{Chigamma}:}
\begin{comment}
\begin{lemma}\label{Chigamma}
Let $\x_\Gamma\in{\W}_\Gamma$ and $H$ be sufficiently small. Denote
$\z_\Gamma=\widetilde{\M}^{-1}_\Gamma\widetilde{\bf R}_{\D,\Gamma}{\M}_\Gamma\x_\Gamma$. Then we have the following estimates.
\begin{align}
\l\w_\Gamma,\z_\Gamma-
\widetilde{\R}_\Gamma \x_\Gamma\r_{\widetilde\M_\Gamma}&\leq Cc\|\x_\Gamma\|_{{\M}_\Gamma}\|{\bf w}_\Gamma\|_{\widetilde{\S}_\Gamma}\label{wlambdaL1},\\
\l\x_\Gamma, {\bf T}\x_{\Gamma}-\x_{\Gamma}\r_{\Z_\Gamma}&\leq C_Zc\|\x_\Gamma\|_{\O_\Gamma} \|\w_\Gamma\|_{\widetilde\O_\Gamma},\label{wlambdaL2}\\
\|\w_\Gamma-\widetilde{\R}_\Gamma\x_{\Gamma}\|_{\widetilde\M_\Gamma}
&\leq C_Mc\|\w_\Gamma\|_{\widetilde{\O}_{\Gamma}} , \text{ and}
\label{wlambdaL3}\\
|\langle\w_\Gamma,\widetilde{\R}_\Gamma{\x}_\Gamma-\w_\Gamma\rangle_{\widetilde{\Z}_\Gamma}|&\leq 
C_Mc\|\w_\Gamma\|^2_{\widetilde{\O}_\Gamma},
\label{wlambdaL4}
\end{align}
%where $C_M=\gamma_l H\beta^{-\frac14}C_{ED},C_Z=\gamma_l\alpha_2, c_3=\gamma_l\alpha_1, c_4=\gamma_u\alpha_1$. $\alpha_1,\alpha_2$ are defined in Lemma~\ref{wdnormS}, $\gamma_l,\gamma_u$ are defined in Lemma~\ref{norm2estimeteAdAgamma1} and Lemma~\ref{ZNL2estimatetilde}.
where $C_{ED}$ is defined in Lemma~\ref{CED} and $c= \sqrt\mue H(\Delta t)^{-\frac12}C_{ED}$. $C,C_M$ and $C_Z$ are positive constants independent of $H,h,\Delta t,r,\mu$ and $\alpha.$
\end{lemma}
\end{comment}
\begin{proof}
We first prove the inequality~\eqref{wlambdaL1}. Let 
$$\z_\Gamma=\widetilde{\M}^{-1}_\Gamma\widetilde{\bf R}_{\D,\Gamma}\widehat{\M}_\Gamma\p_\Gamma=
\widetilde{\M}^{-1}_\Gamma\widetilde{\bf R}_{\D,\Gamma}\widetilde{\R}^T_\Gamma\widetilde{\M}_\Gamma\widetilde{\R}_\Gamma\p_\Gamma
=\widetilde{\M}^{-1}_\Gamma {\bf E}^T_\D\widetilde{\M}_\Gamma\widetilde{\R}_\Gamma\p_\Gamma.$$ 
Then
\begin{align*}
&\l\w_\Gamma,\z_{\Gamma}\r_{\widetilde{\M}_\Gamma}-\l\w_\Gamma,\widetilde{\R}_\Gamma\p_\Gamma\r_{\widetilde{\M}_\Gamma}=
\p^T_\Gamma\widetilde{\R}^T_\Gamma\widetilde{\M}^T_\Gamma{\bf E}_\D{\bf w}_\Gamma-\l\w_\Gamma,\widetilde{\R}_\Gamma\p_\Gamma\r_{\widetilde{\M}_\Gamma} \\
&=\l{\bf E}_\D{\bf w}_\Gamma,\widetilde{\R}_\Gamma\p_\Gamma\r_{\widetilde{\M}_\Gamma}-\l\w_\Gamma,\widetilde{\R}_\Gamma\p_\Gamma\r_{\widetilde{\M}_\Gamma} 
=\l{\bf E}_\D{\bf w}_\Gamma-{\bf w}_\Gamma,\widetilde{\R}_\Gamma\p_\Gamma\r_{\widetilde{\M}_\Gamma}.
%(\widetilde{\L}^{-1}_\Gamma\widetilde{\bf R}_{D,\Gamma}{\L}_\Gamma\lambdae_\Gamma,w_\Gamma)_{\widetilde{L}_\Gamma}-(\widetilde{R}_\Gamma\lambdae_\Gamma,w_\Gamma)_{\widetilde{L}_\Gamma}
\end{align*}
%we will estimate $\l\widetilde{\R}_\Gamma\lambdae_\Gamma,{\bf E}_\D{\bf w}_\Gamma-{\bf w}_\Gamma\r_{\widetilde{\L}_\Gamma}$.
%\textcolor{magenta}{From here, we have}
We have
\begin{align*}
\l{\bf E}_\D{\bf w}_\Gamma-{\bf w}_\Gamma,\widetilde{\R}_\Gamma\p_\Gamma\r_{\widetilde{\M}_\Gamma} &\leq \|\widetilde{\R}_\Gamma\p_\Gamma\|_{\widetilde{\M}_\Gamma}\|{\bf E}_\D{\bf w}_\Gamma-{\bf w}_\Gamma\|_{\widetilde{\M}_\Gamma}= \|\p_\Gamma\|_{\widehat{\M}_\Gamma}\|{\bf E}_\D{\bf w}_\Gamma-{\bf w}_\Gamma\|_{\widetilde{\M}_\Gamma}\\
&= \|\p_\Gamma\|_{\widehat{\M}_\Gamma}\left(\sqrt\mue\|\mathcal{H}_{\P}({\bf E}_\D{\bf w}_\Gamma-{\bf w}_\Gamma)\|\right) \\
&\leq  {C}\|\p_\Gamma\|_{\widehat{\M}_\Gamma}\left(\sqrt{\mue}H |\mathcal{H}_{\P}({\bf E}_{\D}{\bf w}_\Gamma-{\bf w}_\Gamma)|_{H^1}\right)\\
&\leq  {C}\|\p_\Gamma\|_{\widehat{\M}_\Gamma}\left(\sqrt{\mue}{{\frac{H}{\sqrt\gamma_l}}}\|{\bf E}_{\D}{\bf w}_\Gamma-{\bf w}_\Gamma\|_{\widetilde{\S}_\Gamma}\right)\\
&\leq  {C}{{\frac{H}{\sqrt\gamma_l}}}\sqrt{\mue} C_{ED}\|\p_\Gamma\|_{\widehat{\M}_\Gamma}\|{\bf w}_\Gamma\|_{\widetilde{\S}_\Gamma}= {C_3}c_b\|\p_\Gamma\|_{\widehat{\M}_\Gamma}\|{\bf w}_\Gamma\|_{\widetilde{\S}_\Gamma},
%\leq CC_M\|\p_\Gamma\|_{{\O}_\Gamma}\|{\bf w}_\Gamma\|_{\widetilde{\S}_\Gamma}
\end{align*}
where $c_b$ is defined in \EQ{constants}, %:=\sqrt{\mu}\frac{H}{\sqrt{\gamma_l}}C_{ED}$,
and $C_3:=C$, with $C$ denoting the constant arising
from the application of the Poincar\'e inequality in the
second inequality.
The last inequality follows from~\eqref{eq:CED1}. {Hence, we have}
\begin{equation*}
    \l\w_\Gamma,\z_\Gamma-\widetilde{\R}_\Gamma \p_\Gamma\r_{\widetilde\M_\Gamma} \leq C{c_b}\|\p_\Gamma\|_{{\widehat{\M}_\Gamma}}\|{\bf w}_\Gamma\|_{\widetilde{\S}_\Gamma}.
\end{equation*}
%%%%%%%%%%%%%%%%%%%%%%%%%%%%%%%%
{Next, we prove \eqref{wlambdaL2}.} By Lemma~\ref{lowerZ} and Lemma~\ref{HTxdiffererence}, we have
\begin{equation}\label{Tlambdanorm}
\begin{aligned}
\langle \p_\Gamma, {\bf T}\p_{\Gamma} - \p_{\Gamma} \rangle_{\widehat{\Z}_\Gamma} &\leq \sqrt{\mue}  \|\p_\Gamma\|_{\O_\Gamma} 
\|\mathcal{H}_{\P}( {\bf T}\p_{\Gamma} - \p_{\Gamma})\| \\
&\leq \sqrt{\mue} \|\p_\Gamma\|_{\O_\Gamma} 
\left({C_0C_M{\frac{H}{\sqrt\gamma_l}}}\|\w_\Gamma\|_{\widetilde{{\bf O}}_\Gamma}
\right)\\
&{=C_0C_Mc_b \|\p_\Gamma\|_{\O_\Gamma} \|\w_\Gamma\|_{\widetilde{{\bf O}}_\Gamma} }
\end{aligned}
\end{equation}
Now, {we prove \eqref{wlambdaL3}}. By~Lemma~\ref{wxerror}, we have
\begin{align*}
\|\w_\Gamma - \widetilde{\R}_\Gamma \p_\Gamma\|_{\widetilde{\bf M}_\Gamma}
&=\sqrt\mue\|{\H}_{\P}(\w_\Gamma -\widetilde{\R}_\Gamma \p_\Gamma)\|\leq C_M\sqrt{\mue}{\frac H{\sqrt\gamma_l}}C_{ED}\|\w_\Gamma\|_{\widetilde{{\bf O}}_\Gamma}\\
&{\leq C_Mc_b\|\w_\Gamma\|_{\widetilde{{\bf O}}_\Gamma}}.
\end{align*}
{Finally, we prove \eqref{wlambdaL4}.} By Lemma~\ref{lowerZ} and Lemma~\ref{wxerror}, we have
\begin{align*}
&\left|\langle \w_\Gamma, \widetilde{\R}_\Gamma \p_\Gamma - \w_\Gamma \rangle_{\widetilde{\Z}_\Gamma} \right| 
\leq \sqrt{\mue}\|\w_\Gamma\|_{\widetilde{{\bf O}}_\Gamma} \left\| \H_{\P}(\w_\Gamma - \widetilde{\R}_\Gamma \p_\Gamma) \right\|\\
&\leq{C_M \sqrt\mue \|\w_\Gamma\|_{\widetilde{{\bf O}}_\Gamma}\frac H{\sqrt\gamma_l}\|\w_\Gamma\|_{\widetilde{{\bf O}}_\Gamma}= C_Mc_b\|\w_\Gamma\|^2_{\widetilde{{\bf O}}_\Gamma}.}
 %\leq Cc_4\|\w\|_{\widetilde{\M}_\Gamma}(\|\w\|_{\widetilde{\M}_\Gamma}+\|\p_{\Gamma}\|_{\M_\Gamma}),
\end{align*}
%where $c_4=\gamma_u \alpha_1$,}
%the first inequality follows from~Lemma~\ref{ZNL2estimatetilde}, the second inequality follows from~\eqref{TAdnormSw1}.
\end{proof}
%%%%%%%%%

\section{Numerical experiments}
{To confirm our theoretical results and demonstrate the robustness of
  the BDDC-preconditioned GMRES solver, we conducted numerical
  experiments in MATLAB for the model problem
  \eqref{eq:modelproblem}. We set the spatial domain to be $\Omega =
  [0,1]^2$, which we then decomposed into $N=N_b \times N_b$ rectangular
  subdomains. We partitioned each subdomain using a triangular
  mesh. We set the subdomain diameter to be $H = 1/N_b$ and the mesh
  size to be $h$. We conducted our experiments for various $\lambda =
  r + i \mu$ {with $r>0$} and $\rho$. We used vertex and edge average constraints for the BDDC preconditioner and stopped the GMRES iterations when the relative $l^2$-norm of the residual was smaller than $ 10^{-8}$.}

We considered two cases for $\rho$, with four subcases in Case 1. 
\begin{itemize}
  \item Case 1: $\rho(\x)$ is constant throughout $\Omega$.
  \begin{itemize}
  \item Case 1.1: {$r$ and $|\mu|$ are small,} $\frac{|\mu|}{\sqrt{r}}$ is small, but $\frac{|\mu|}{r}$ is large.
  \item Case 1.2: $r$ is small and $|\mu|$ is large.
  \item Case 1.3: $r$ is large and $|\mu|$ is large.
  \item Case 1.4: $r$ is large and $|\mu|$ is small.
\end{itemize}
  \item Case 2: $\rho(\x)$ has the checker-board pattern:
\end{itemize}
\begin{center}
  \begin{tikzpicture}[scale=1]
  \node[text width=2cm] at (1.25,1)  { $\rho=10^6$};
\node[text width=2cm] at (1.25,3)   { $\rho=10^{-6}$};
\node[text width=2cm] at (3.25,1)   { $\rho=10^{-6}$};
\node[text width=2cm] at (3.25,3)   { $\rho=10^6$};
 \draw [-,line width=0.25mm, black ] (0,0) -- (4,0);
 \draw [-,line width=0.25mm, black ] (0,0) -- (0,4);
 \draw [-,line width=0.25mm, black ] (4,4) -- (4,0);
 \draw [-,line width=0.25mm, black ] (4,4) -- (0,4);
\draw [-,line width=0.25mm, black ] (0,2) -- (4,2);
\draw [-,line width=0.25mm, black ] (2,0) -- (2,4);
\node[right] at (4,0) {$\Omega$};
\end{tikzpicture}
\end{center}
In Case 2, we picked several choices of $(r, \mu)$ from Case 1 to test the convergence rate of the algorithm with jump coefficients. We note that our theoretical results require the subdomain size $H$
 to be extremely small in the presence of such large coefficient jumps. Nevertheless, our numerical experiments demonstrate that the proposed algorithms can be applied to this more challenging setting without any apparent difficulty.
 
{In the experiments, we first fixed the problem size $H/h = 8$ and
  varied the number of subdomains. We then fixed the number of
  subdomains to be $8\times 8$ and varied the problem size. The number of GMRES iterations required for solution convergence are listed in a table for each case.}

\begin{table}[H]
\centering
\caption{{Case 1.1: $r$ and $|\mu|$ small, $\frac{|\mu|}{\sqrt{r}}$ small, $\frac{|\mu|}{r}$ large}}
\begin{tabular}{|cc|cccc|}
\hline
\multicolumn{2}{|c|}{$(r, \mu)$} & $(10^{-6}, 10^{-4})$ & $(10^{-6}, 10^{-3})$ & $(10^{-5}, 10^{-3})$ & $(10^{-4}, 10^{-2})$ \\
\hline
\multirow{3}{*}{\# sub} & $8 \times 8$   & 5 & 5 & 5 & 5 \\
                        & $16 \times 16$ & 5 & 5 & 5 & 5 \\
                        & $32 \times 32$ & 5 & 5 & 5 & 5 \\
\hline
\multirow{3}{*}{$H/h$}  & 8  & 5 & 5 & 5 & 5 \\
                        & 16 & 6 & 6 & 6 & 6 \\
                        & 32 & 8 & 8 & 8 & 8 \\
\hline
\end{tabular}
\end{table}

\begin{table}[H]
\centering
\caption{{Case 1.2: $r$ small, $|\mu|$ large}}
\begin{tabular}{|cc|cccc|}
\hline
\multicolumn{2}{|c|}{$(r, \mu)$} & $(10^{-3}, 10^2)$ & $(10^{-2}, 10^2)$ & $(10^{-1}, 10^2)$ & $(1, 10^2)$ \\
\hline
\multirow{3}{*}{\# sub} & $8 \times 8$   & 5 & 5 & 5 & 5 \\
                        & $16 \times 16$ & 5 & 5 & 5 & 5 \\
                        & $32 \times 32$ & 4 & 4 & 4 & 4 \\
\hline
\multirow{3}{*}{$H/h$}  & 8  & 5 & 5 & 5 & 5 \\
                        & 16 & 6 & 6 & 6 & 6 \\
                        & 32 & 7 & 7 & 7 & 7 \\
\hline
\end{tabular}
\end{table}

\begin{table}[H]
\centering
\caption{{Case 1.3: $r$ large, $|\mu|$ large}}
\begin{tabular}{|cc|cccc|}
\hline
\multicolumn{2}{|c|}{$(r, \mu)$} & $(10^2, 10^2)$ & $(10^2, -10^2)$ & $(10^3, 10^3)$ & $(10^3, 10^4)$ \\
\hline
\multirow{3}{*}{\# sub} & $8 \times 8$   & 5 & 5 & 4 & 3 \\
                        & $16 \times 16$ & 4 & 4 & 4 & 4 \\
                        & $32 \times 32$ & 4 & 4 & 4 & 3 \\
\hline
\multirow{3}{*}{$H/h$}  & 8  & 5 & 5 & 4 & 3 \\
                        & 16 & 6 & 6 & 5 & 4 \\
                        & 32 & 7 & 7 & 5 & 4 \\
\hline
\end{tabular}
\end{table}

\begin{table}[H]
\centering
\caption{{Case 1.4: $r$ large, $|\mu|$ small}}
\begin{tabular}{|cc|cccc|}
\hline
\multicolumn{2}{|c|}{$(r, \mu)$} & $(10^2, 10^{-2})$ & $(10^3, 10^{-2})$ & $(10^4, 10^{-2})$ & $(10^4, 10^{-3})$ \\
\hline
\multirow{3}{*}{\# sub} & $8 \times 8$   & 5 & 3 & 2 & 2 \\
                        & $16 \times 16$ & 5 & 4 & 3 & 3 \\
                        & $32 \times 32$ & 4 & 4 & 3 & 3 \\
\hline
\multirow{3}{*}{$H/h$}  & 8  & 5 & 3 & 2 & 2 \\
                        & 16 & 6 & 4 & 3 & 3 \\
                        & 32 & 7 & 5 & 3 & 3 \\
\hline
\end{tabular}
\end{table}

\begin{table}[H]
\centering
\caption{{Case 2: Jump coefficients}}
\begin{tabular}{|cc|ccccc|}
\hline
\multicolumn{2}{|c|}{$(r, \mu)$} & $(10^{-6}, 10^{-4})$ & $(10^{-2}, 10^2)$ & $(10^2, 10^{-2})$ & $(10^2, -10^2)$ & $(10^3, 10^3)$ \\
\hline
\multirow{3}{*}{\# sub} & $8 \times 8$   & 9 & 9 & 9 & 9 & 7 \\
                        & $16 \times 16$ & 9 & 9 & 8 & 8 & 7 \\
                        & $32 \times 32$ & 8 & 8 & 8 & 8 & 7 \\
\hline
\multirow{3}{*}{$H/h$}  & 8  & 9  & 9  & 9  & 9  & 7  \\
                        & 16 & 11 & 11 & 10 & 10 & 9  \\
                        & 32 & 13 & 13 & 12 & 12 & 11 \\
\hline
\end{tabular}
\end{table}

{Our overarching observation is that throughout all the cases, as we varied different parameters, the number of GMRES iterations required for solution convergence did not change drastically. In particular, we can see that as we increased the number of subdomains while fixing the problem size $H/h = 8$, the number of iterations remained constant, and in some cases, decreased. Furthermore, the number of iterations was consistent for various choices of $(r, \mu)$. Notably, for Case 1 (the case without jump coefficients), as we varied the number of subdomains and $(r, \mu)$, the maximum number of iterations was $5$, and most cases required that many iterations. Meanwhile, when we fixed $H/h = 8$ and varied the number of subdomains, the number of iterations increased only slightly. This aligns with our main result in Theorem \ref{bigresultlemma}; that is, the number of iterations required for convergence is independent of the number of subdomains and $\lambda$, and is weakly dependent on the problem size $H/h$.}

{For each subcase, we have more specific observations. As seen in the choice of $C_{ED}$, we require either $\frac{|\mu|}{r}$ small or, failing that, $\frac{|\mu|}{\sqrt{r}}$ small. Certain applications (e.g. in parallel-in-time methods) involve sequences of $r$ and $\mu$, resulting in large $\frac{|\mu|}{r}$ yet small $\frac{|\mu|}{\sqrt{r}}$. Therefore, in Case 1.1, we set $r$ and $\mu$ to satisfy these conditions. We can see that, regardless of how large $\frac{|\mu|}{r}$ was, the number of iterations stayed the same throughout all choices of $(r, \mu)$. When we varied only the number of subdomains, the number of iterations was constant at $5$ for all $(r, \mu)$. Meanwhile, when we varied $H/h$, the number of iterations increased very slightly. All of these observations support our main theorem.}

{We observed similar trends in Cases 1.2 and 1.3, as both cases ended up having about the same number of iterations between different $(r, \mu)$ as we varied other parameters. Notably, in Case 1.3, we had large values for both $r$ and {$|\mu|$}. This actually led to the corresponding problems requiring $1$ to $4$ less iterations to converge than for smaller $r$ and {$|\mu|$}. We note that having larger coefficients for the relatively well-conditioned mass matrix $M$ makes the problem in \eqref{step2eq} easier to solve, as the term $rM$ dominates over the ill-conditioned stiffness matrix $K$ on the diagonal of $\mathbf{A}$.}

{We expected Case 1.4 to perform the best because, multiplied by a large $r$, the mass matrix $M$ would dominate over the stiffness matrix $K$ on the diagonal, and $-\mu M$ would be small, making $\mathbf{A}$ an almost-diagonal matrix. Indeed, we can see that $(r, \mu) = (10^4, 10^{-2})$ required only $3$ iterations for both $32 \times 32$ subdomains and $H/h = 32$. Since we expect the number of iterations to increase slightly for larger $H/h$, this result is noteworthy. In fact, other choices of $(r, \mu)$ in Case 1.4 required only $2$ to $3$ iterations for both fixed $H/h$ and fixed the number of the  subdomains, while most other cases required $4$ to $5$ and $5$ to $8$ iterations, respectively. However, for $(r, \mu)$ that do not differ by as large a magnitude, the number of iterations does not stray from the norm.}

{For Case 2, in which the jump coefficients range from $10^{-6}$ to $10^6$, the number of iterations for each pair of $(r, \mu)$ increases by a factor of approximately two compared to the corresponding problem without jump coefficients. Nevertheless, given the substantial magnitude of the coefficient jumps, this increase is relatively modest. Furthermore, the number of iterations remains stable as the number of subdomains varies, staying between 7 and 9 across all choices of $(r, \mu)$. A more noticeable increase in the iteration counts is observed as $\frac{H}{h}$ varies; however, the overall behavior remains consistent with that observed in the constant-coefficient case.}
%{As for Case 2, where we had the jump coefficients ranging from $10^{-6}$ to $10^6$, the number of iterations for each $(r, \mu)$ increased by a factor of about 2 compared to the same problem without jump coefficients. However, considering the size of the jump, this increase is not drastic. Also, the number of iterations remained consistent when we varied the number of subdomains, staying between between $7$ to $9$ throughout all choices of $(r, \mu)$. The iterations increased more noticeably when we varied $H/h$, \xuemin{but the overall behavior still consistent with the constant coefficient situation. }
%{supports our theorem, as the number of iterations did not increase significantly as we increased $H/h$.} The maximum number of iterations required for convergence in these experiments was $13$. One instance where this occurred was for $(r, \mu) = (10^{-6}, 10^{-4})$, $H/h = 32$. Compared to the same problem without jump coefficients, the number of iterations increased by a factor of $1.625$, which is not surprising. The $(r, \mu)$ that experienced the largest relative increase in number of iterations was $(1000, 1000)$. The problem without jump coefficients required $5$ iterations for convergence, while the problem with jump coefficients required $11$ iterations, increasing by a factor of $2.2$. This increase is likely due to the larger coefficients combined with the large jump (?). However, like in the non-jump coefficient case, this choice of $(r, \mu)$ required less iterations to converge than other $(r, \mu)$.}

{In all cases, we reiterate that the number of iterations increased only slightly, if at all, as we changed various parameters, thus supporting Theorem \ref{bigresultlemma}. Therefore, our numerical experiments all support our main result.}

\section{Conclusion}
In this paper, we presented a BDDC-preconditioned GMRES method for solving linear systems that result from the finite element discretization of reaction-diffusion equations with complex coefficients. Our analysis, operating under three assumptions, showed that the number of BDDC-preconditioned GMRES iterations required for convergence was independent of the number of subdomains and the complex {reaction} coefficient $\lambda$ and weakly dependent on the subdomain problem size. 
%Numerical experiments confirmed that for choices of $\lambda$ corresponding to common applications of such complex systems, as %complex-shifted Laplacian preconditioners and 
{Numerical experiments demonstrate that, for values of $\lambda$
 arising in common applications of complex-valued systems, such as those associated with ParaDiag, the iteration counts remain essentially constant as the number of subdomains increases and grow only slightly with mesh refinement. Although the convergence bound established in our analysis is not sharp in the presence of discontinuous diffusion coefficients across subdomain interfaces, our numerical results show that the iteration counts remain bounded and are only slightly higher than those observed for continuous coefficients. In future work, we will investigate whether appropriate scaling techniques can eliminate the dependence on coefficient jumps across subdomain interfaces. We will also explore combining PRESB with our BDDC methods to further improve the robustness of the resulting preconditioners.}
%\xuemin{those arising from the ParaDiag}, the iteration counts remained constant when varying the number of subdomains and increased very slightly as the mesh was refined.
%Although the convergence bound in our analysis is not sharp with respect to discontinuous coefficients across the subdomain interfaces, our numerical experiments showed that the iteration counts remained constant and only slightly larger than the continuous case. \xuemin{In our future work, we will explore the possibility to use the scaling techniques to remove the dependence of the coefficient jump across subdomain interfaces and also study the combination of PRESB and our BDDC methods to enhance the robustness.}

\bibliography{rs.bib}
\bibliographystyle{abbrv}

\end{document}